\documentclass[11pt,reqno]{amsart}

\usepackage[T1]{fontenc}
\usepackage{lmodern}
\usepackage{microtype}
\usepackage[margin=1.1in]{geometry}
\usepackage{amssymb}
\usepackage{mathrsfs}
\usepackage{booktabs}
\usepackage{tabularx}
\usepackage{xcolor}
\usepackage{hyperref}

\hypersetup{
  colorlinks=true,
  linkcolor=black,
  citecolor=black,
  urlcolor=black,
  pdftitle={On the classification of maximal commutative nilpotent subalgebras of index n-2 in the algebra of n x n matrices over an arbitrary field}
}

\numberwithin{equation}{section}

\theoremstyle{plain}
\newtheorem{theorem}{Theorem}[section]
\newtheorem{lemma}[theorem]{Lemma}
\newtheorem{proposition}[theorem]{Proposition}
\newtheorem{corollary}[theorem]{Corollary}
\theoremstyle{definition}
\newtheorem{definition}[theorem]{Definition}
\newtheorem{notation}[theorem]{Notation}
\newtheorem{remark}[theorem]{Remark}

\newcommand{\F}{\mathbb{F}}
\newcommand{\GL}{\mathrm{GL}}
\newcommand{\doi}[1]{\href{https://doi.org/#1}{doi:\nolinkurl{#1}}}

\begin{document}

\title[Maximal commutative nilpotent subalgebras of index $n-2$]{On the classification of maximal commutative nilpotent subalgebras of index $n-2$ in the algebra of $n\times n$ matrices over an arbitrary field}

\author{Viktor Shchastnyi}
\address{Department of Higher Algebra, Faculty of Mechanics and Mathematics, Moscow State University, Moscow, Russia}
\email{shchastnyiva@my.msu.ru}
\subjclass[2020]{Primary 15A30; Secondary 15A27, 16S50, 13E10}
\keywords{commutative nilpotent matrix algebra, nilpotency index, maximal commutative subalgebra, Kravchuk signature, regular representation}

\begin{abstract}
We continue the author's study of commutative nilpotent subalgebras $S$ that are maximal with respect to inclusion and have nilpotency index $n-2$ in the matrix algebra $M_n(\F)$ over an arbitrary field $\F$.
We consider the subalgebras that admit a strictly upper triangular realization with a singleton set $I(S)$ of common zero positions on the first superdiagonal.
For $n\geq7$ such subalgebras are isomorphic to algebras $\mathcal C(\alpha,\kappa,\delta)$ that depend on three parameters.
For these algebras we construct explicit matrix representatives $\mathcal R(\alpha,\kappa,\delta)$ by means of the regular representation, classify the algebras up to isomorphism over an arbitrary field, and describe their singleton strictly upper triangular realizations.
As a result we obtain a classification of the subalgebras in question up to conjugacy.
Small dimensions are treated separately.
For $n=6$ we classify the singleton case, and the answer depends on whether the characteristic of the field equals $2$ or $3$.
For $n=5$ we classify, up to conjugacy, all maximal commutative nilpotent subalgebras of nilpotency index $3$ in terms of similarity classes of symmetric bilinear forms and classes of binary quadratic forms.
\end{abstract}

\maketitle

\section{Introduction}\label{s1}

Let $M_n(\F)$ be the algebra of $n\times n$ matrices over a field~$\F$.
Over the field of complex numbers, the maximal (with respect to inclusion) commutative nilpotent subalgebras of $M_n(\F)$ of various nilpotency indices were described in the monograph \cite{Suprunenko2003}.
Maximal commutative nilpotent subalgebras of index $n-1$ were studied in \cite{MCN2026, Markova2016, Pavlov1967}.
The present paper is a direct continuation of \cite{POMI2026}, which deals with subalgebras of index $n-2$ over an arbitrary field.

Every nilpotent subalgebra of $M_n(\F)$ is conjugate to a subalgebra of the algebra $N_n(\F)$ of strictly upper triangular matrices (see, e.g., \cite[Chap.~2, Theorem~6]{Suprunenko2003}).
For a subalgebra $S\subseteq N_n(\F)$ we denote by $I(S)$ the set of indices of those positions of the first superdiagonal at which all matrices in $S$ have zero entries.
This set was introduced in \cite{MCN2026} for subalgebras of index $n-1$ and studied in \cite{POMI2026} for subalgebras of index $n-2$.
In particular, it is shown in \cite{POMI2026} that for subalgebras of index $n-2$ the set $I(S)$ is nonempty and consists either of one block of consecutive indices of length at most $4$ or of two such blocks of length at most $2$, and the present paper is devoted to the singleton case $I(S)=\{i\}$.

The singleton case is singled out by the method of \cite{POMI2026}.
If the set $I(S)$ consists of a single index, then the first superdiagonal of the matrices in $S$ can be reduced to a normal form in which it is constant on either side of the zero position (Lemma~\ref{lem:singleton_normalization}).
This makes it possible to find in $S$ a matrix of rank $n-2$ and nilpotency index $n-2$ and to obtain an explicit multiplication table in its Jordan basis.
If $|I(S)|\geq2$, then $I(S)$ is either one block of at least two consecutive indices or a union of two blocks.
In the latter case the first superdiagonal may split into three nonzero parts, and the functionals on these parts are, in general, linearly independent.
In neither case does the argument described above apply directly.
For this reason the remaining configurations of the set $I(S)$ require a different technique and are not considered in the present paper.

It is shown in \cite{POMI2026} that if $S$ is a maximal commutative nilpotent subalgebra of index $n-2$ with $I(S)=\{i\}$, where $n\geq7$ and $3\leq i\leq n-3$, then $S$ has dimension $n-1$ and, in the Jordan basis of a suitable matrix $A\in S$ with blocks of sizes $n-2$ and $2$, has a basis $A,A^2,\ldots,A^{n-3},Y,Z$ whose multiplication is given by an explicit table with three parameters $\alpha,\kappa,\delta\in\F$.
In other words, $S$ is isomorphic to one of the algebras of a three-parameter family, which we denote by $\mathcal C(\alpha,\kappa,\delta)$ (Notation~\ref{notn:singleton_c}).
In the present paper this result is developed into a classification up to conjugacy.

The paper is organized as follows.
In Section~\ref{sec:prelim} we collect the necessary notation and results from \cite{POMI2026}, construct explicit matrix representatives $\mathcal R(\alpha,\kappa,\delta)\subseteq N_n(\F)$ of the algebras $\mathcal C(\alpha,\kappa,\delta)$ by means of the regular representation, and prove that the subalgebra $S$ is conjugate either to $\mathcal R(\alpha,\kappa,\delta)$ or to its image under the reflection in the antidiagonal (Theorem~\ref{thm:POMI2026_main}).

In Section~\ref{sec:classification} the algebras $\mathcal C(\alpha,\kappa,\delta)$ are classified up to isomorphism over an arbitrary field.
In addition to the classes that exist over $\mathbb C$, there arise classes parametrized by the quotient groups $\F^*/(\F^*)^2$ and, for $3\mid n$, by the quotient group $\F^*/(\F^*)^3$, while in characteristic $2$ an additional invariant appears for even $n$.
Here and below $\F^*$ denotes the multiplicative group of the field $\F$, and $(\F^*)^k$ denotes its subgroup consisting of the $k$th powers of elements of $\F^*$.

In Section~\ref{sec:realizations}, for every value $3\leq i\leq n-3$ and every type of the subalgebra $S$, we describe the possible values of the parameters $\alpha$ and $\delta$ and construct the corresponding strictly upper triangular realizations.
In Section~\ref{sec:edge} we treat the boundary values $i=2$ and $i=n-2$, and in Section~\ref{sec:summary} we state the final classification for $n\geq7$ (Theorem~\ref{thm:singleton_n_ge7_classification}).
For $n\geq8$ and $\F=\mathbb C$ the singleton case covers eight of the fourteen classes in \cite{Suprunenko2003}, while over an algebraically closed field of characteristic $2$ there are nine classes for even $n$.

Sections~\ref{sec:n6} and~\ref{sec:n5} are devoted to the small dimensions $n=6$ and $n=5$, in which the results of \cite{POMI2026} on the structure of the subalgebra $S$ are only partially applicable.
For $n=6$ we obtain a classification of the singleton case (Theorem~\ref{thm:n6_classification}).
For the central value $i=3$ the answer depends on the characteristic of the field, which does not happen for $i=3$ when $n\geq7$.
The subalgebras of independent type with one-dimensional annihilator form a family parametrized by the elements of the quotient group $\F^*/(\F^*)^3$ up to inversion, and among the subalgebras of dependent type one additional conjugacy class arises when $\operatorname{char}\F=2$ and one when $\operatorname{char}\F=3$.

For $n=5$ the nilpotency index equals $3$, and with the help of the Kravchuk signature we classify, up to conjugacy, all maximal commutative nilpotent subalgebras of this index without any assumptions on the set $I(S)$ (Theorem~\ref{thm:n5_classification}).
The conjugacy classes in this case are described by the similarity classes of nondegenerate symmetric bilinear forms on spaces of dimension $2$ and $3$ and by the classes of binary quadratic forms.
For $\F=\mathbb C$ the singleton case with $n=6$ covers six of the fourteen classes in \cite[Chap.~3, \S~2, Theorem~2]{Suprunenko2003}, and for $n=5$ we obtain all ten classes listed there.

Throughout the paper the field $\F$ is arbitrary, and no restrictions are imposed on its characteristic or cardinality.

It is natural to compare the classification obtained here with the known constructions of maximal commutative subalgebras of matrix algebras.
Brown and Call constructed maximal commutative matrix subalgebras with identity by idealizing a module with zero annihilator \cite[Theorem~3]{BrownCall1993}.
Another construction due to Brown is based on adjoining an element some power of which equals a given nonzero element of the socle \cite[Theorem~3]{Brown1994}.
To compare our results with these papers, we associate with a subalgebra $S$ the algebra $\mathbb{F}\mathbf{1}\oplus S$ with identity adjoined, whose radical coincides with $S$.
The relation between these constructions and the classification of the singleton case for $n\geq7$ is established in Proposition~\ref{prop:singleton_brown}.
A comparison with the results of Laffey, Brown, and Song in small dimensions is given in Sections~\ref{sec:n6} and~\ref{sec:n5}.

\section{Notation and preliminary results}
\label{sec:prelim}
In this section we collect the notation, definitions, and results of \cite{POMI2026} that are used below, and we construct the regular representations of the algebras $\mathcal C(\alpha,\kappa,\delta)$.
We denote by $N_n(\F)$ the subalgebra of nilpotent upper triangular matrices in $M_n(\F)$, by $E$ the identity matrix of order $n$, by $E_{i,j}$ a matrix unit, and by $\langle S\rangle_\F$ the linear span of a subset $S$ of a vector space over $\F$.
For subalgebras $S_1,S_2\subseteq M_n(\F)$ we write $S_1\sim S_2$ if they are conjugate in $M_n(\F)$, that is, if $S_2=TS_1T^{-1}$ for some matrix $T\in\GL_n(\F)$.
We write $\mathcal A_1\simeq\mathcal A_2$ for an isomorphism of algebras over $\F$.
Maximality of a commutative nilpotent subalgebra always means maximality with respect to inclusion among all commutative nilpotent subalgebras of $M_n(\F)$.

Recall that the \emph{nilpotency index} of a nilpotent algebra $\mathcal A$ is the least positive integer $k$ for which $\mathcal A^k=(0)$, that is, the product of any $k$ elements of $\mathcal A$ is zero.
The \emph{nilpotency index} of an element $a\in\mathcal A$, in particular of a nilpotent matrix, is the least positive integer $k$ for which $a^k=0$.
The largest of the nilpotency indices of the elements of $\mathcal A$ is called its \emph{nil-index}.

\begin{definition}
\label{defn:annihilator}
The \emph{annihilator} of a commutative algebra $\mathcal A$ is the ideal $\operatorname{Ann}\mathcal A=\{a\in\mathcal A\mid a\mathcal A=(0)\}$.
\end{definition}

We need the following definitions and results from \cite[Chap.~2, \S\S~5--7]{Suprunenko2003}.

\begin{definition}
\label{defn:signature}
Let $S$ be a maximal commutative nilpotent subalgebra of $M_n(\F)$ of nilpotency index $k>2$.
Put
\[
    \nu=n-\dim_\F\sum_{X\in S}\operatorname{im}X,
    \qquad
    \mu=\dim_\F\bigcap_{X\in S}\ker X.
\]
The triple $(\nu,\,n-\nu-\mu,\,\mu)$ is called the \emph{Kravchuk signature} of the subalgebra $S$.
\end{definition}

The Kravchuk signature does not change under conjugation.

\begin{definition}
\label{defn:regular}
Let $\mathcal C$ be a commutative nilpotent algebra of dimension $n-1$, and let $B=\F\mathbf 1\oplus\mathcal C$ be the algebra obtained from $\mathcal C$ by adjoining an identity $\mathbf 1$.
The \emph{regular representation (of degree $n$)} of the algebra $\mathcal C$ is the subalgebra of $\operatorname{End}_\F(B)\simeq M_n(\F)$ consisting of the operators of multiplication by elements of $\mathcal C$.
\end{definition}

A different choice of basis in $B$ replaces the regular representation by a conjugate subalgebra, and isomorphic algebras have conjugate regular representations.

\begin{theorem}[{\cite[Chap.~2, \S\S~5--7]{Suprunenko2003}}]
\label{thm:kravchuk}
Let $S$ be a maximal commutative nilpotent subalgebra of $M_n(\F)$ of nilpotency index $k>2$ with Kravchuk signature $(\nu,\,n-\nu-\mu,\,\mu)$.
Then the following assertions hold.
\begin{enumerate}
    \item $\dim_\F\operatorname{Ann}S=\nu\mu$.
    \item The subalgebra $S^{T}$ obtained by transposing all matrices in $S$ is a maximal commutative nilpotent subalgebra of the same index with signature $(\mu,\,n-\nu-\mu,\,\nu)$.
    \item If $\nu=1$, then $\dim_\F S=n-1$ and $S$ is conjugate to its regular representation of degree $n$.
    In particular, two maximal commutative nilpotent subalgebras with $\nu=1$ are conjugate if and only if they are isomorphic.
\end{enumerate}
\end{theorem}

Over an arbitrary field, every nilpotent subalgebra $\mathcal A\subseteq M_n(\F)$ is taken by conjugation to a strictly upper triangular subalgebra (see, e.g., \cite[Chap.~2, Theorem~6]{Suprunenko2003}), and maximality and the nilpotency index are preserved.
Therefore, throughout what follows, $S$ is a maximal commutative nilpotent subalgebra of nilpotency index $n-2$, and after conjugation we assume that $S\subseteq N_n(\F)$.

\begin{notation}
\label{notn:f_j}
For $j\in\{1,\ldots,n-1\}$ and $X=(x_{p,q})\in S$ put $f_j(X)=x_{j,j+1}$.
This defines linear functionals $f_j:S\to\F$.
Further, we denote
\[
    I(S)=\{j\in\{1,\ldots,n-1\}\mid f_j(X)=0\ \ \forall X\in S\}.
\]
\end{notation}

\begin{remark}
\label{rem:i_s_not_invariant}
The set $I(S)$ is determined by the chosen strictly upper triangular realization and is not an invariant of the conjugacy class in $M_n(\F)$.
We give an example.
Let $n\geq6$ and
\[
\begin{gathered}
    \widetilde U=E_{1,2}+\sum_{j=3}^{n-1}E_{j,j+1},
    \qquad
    T_0=E_{1,n-1}+E_{2,n},\\
    \mathcal B_0=\langle \widetilde U,\widetilde U^2,\ldots,\widetilde U^{n-3},T_0,E_{1,n}\rangle_\F.
\end{gathered}
\]
Then $\mathcal B_0\subseteq N_n(\F)$ is a commutative nilpotent subalgebra of nilpotency index $n-2$ generated by the matrices $\widetilde U$ and $T_0$, and $I(\mathcal B_0)=\{2\}$.
This subalgebra is maximal (see the proof of Proposition~\ref{prop:singleton_i2_classification}).
Let $P$ be the permutation matrix that interchanges the second and third vectors of the standard basis.
Then the subalgebra $P\mathcal B_0P^{-1}$ also lies in $N_n(\F)$ and is generated by the matrices
\[
    P\widetilde UP^{-1}=E_{1,3}+E_{2,4}+\sum_{j=4}^{n-1}E_{j,j+1},
    \qquad
    PT_0P^{-1}=E_{1,n-1}+E_{3,n}.
\]
All matrices of this subalgebra have zero entries at the positions $(1,2)$, $(2,3)$, and $(3,4)$, and hence $I(P\mathcal B_0P^{-1})=\{1,2,3\}$.
Thus, the conjugate subalgebras $\mathcal B_0$ and $P\mathcal B_0P^{-1}$ have different sets $I$.
Further examples are contained in Table~\ref{tab:n_ge7}, which accompanies Theorem~\ref{thm:singleton_n_ge7_classification}.
For instance, the subalgebra $\mathcal R(0,0,1)$ is conjugate both to a subalgebra with singleton set $\{2\}$ and to a subalgebra with singleton set $\{n-3\}$.
\end{remark}

Consider the map
\[
    \varphi:M_n(\F)\longrightarrow M_n(\F),
    \qquad
    \varphi(A)=JA^{T}J,
    \qquad
    J=\sum_{r=1}^{n}E_{r,n+1-r},
\]
which acts as the reflection in the antidiagonal.
Its properties were established in \cite[Proposition~1]{MCN2026} and \cite[Section~3]{POMI2026}.
Namely, $\varphi$ is an antiautomorphism of $M_n(\F)$, it preserves the subalgebra $N_n(\F)$, that is, $\varphi(N_n(\F))=N_n(\F)$, and we have
\begin{equation}
\label{eq:phi_f}
    f_{n-j}(\varphi(X))=f_j(X),
    \qquad X\in N_n(\F),\quad 1\leq j\leq n-1,
\end{equation}
and, consequently,
\begin{equation}
\label{eq:phi_i}
    I(\varphi(S))=\{n-j\mid j\in I(S)\}.
\end{equation}
If the subalgebra $S$ is commutative, then $\varphi(S)\simeq S$, and $\varphi$ preserves maximality and the nilpotency index.
Since $\varphi$ is the composition of the transposition and the conjugation by the matrix $J$, item~2 of Theorem~\ref{thm:kravchuk} shows that $\varphi$ interchanges the first and third entries of the Kravchuk signature.

Now let $I(S)=\{i\}$.
Put $u=f_1$ and $v=f_{n-1}$.
We recall the lemma on the normal form of the first and second superdiagonals, which is the starting point for the study of the singleton case in \cite{POMI2026}.

\begin{lemma}[{\cite[Lemma~2]{POMI2026}}]
\label{lem:singleton_normalization}
Let $n\geq6$ and $I(S)=\{i\}$.
Then $2\leq i\leq n-2$, and after conjugation we may assume that for all $X=(x_{r,s})\in S$
\begin{equation}
\label{eq:singleton_first_superdiag}
\begin{aligned}
    x_{j,j+1}&=u(X), &&1\leq j\leq i-1,\\
    x_{i,i+1}&=0,\\
    x_{j,j+1}&=v(X), &&i+1\leq j\leq n-1,
\end{aligned}
\end{equation}
where $u,v$ are nonzero linear functionals on $S$, and
\begin{equation}
\label{eq:singleton_second_zero}
    x_{i-1,i+1}=x_{i,i+2}=0.
\end{equation}
\end{lemma}

\begin{definition}
\label{defn:type}
Let $S\subseteq N_n(\F)$ be a commutative nilpotent subalgebra of nilpotency index $n-2$ with $I(S)=\{i\}$.
We say that $S$ is of \emph{dependent type} if the functionals $f_{i-1}$ and $f_{i+1}$ are linearly dependent on $S$, and of \emph{independent type} otherwise.
\end{definition}

By Lemma~\ref{lem:singleton_normalization}, the subalgebra $S$ is of dependent type if and only if the functionals $u$ and $v$ are linearly dependent.
The conjugation in Lemma~\ref{lem:singleton_normalization} does not change the type, and it follows from \eqref{eq:phi_f} that $\varphi(S)$ has the same type as $S$.

For $X\in S$ put
\begin{equation}
\label{eq:singleton_internal_abc}
    \chi_1(X)=x_{i-2,i+1},
    \qquad
    \chi_2(X)=x_{i-1,i+2},
    \qquad
    \chi_3(X)=x_{i,i+3}.
\end{equation}
The following proposition describes the relation between the type of the subalgebra $S$, the location of the zero position $i$, and the functionals $\chi_1,\chi_2,\chi_3$, and provides a matrix in $S$ with Jordan blocks of sizes $n-2$ and $2$.

\begin{proposition}[{\cite[Proposition~2]{POMI2026}}]
\label{prop:singleton_internal_uv}
Let $n\geq7$, $3\leq i\leq n-3$, and let conditions \eqref{eq:singleton_first_superdiag}, \eqref{eq:singleton_second_zero} be satisfied.
Then the following assertions hold.
\begin{enumerate}
    \item If $S$ is of independent type, then $i=3$ or $i=n-3$.
    For $i=3$ we have
    \begin{equation}
    \label{eq:singleton_internal_abc_independent}
        \chi_1=-\zeta u+\rho v,
        \qquad \zeta,\rho\in\F,\quad \rho\ne0.
    \end{equation}

    \item If $S$ is of dependent type, then after conjugation by a diagonal matrix that preserves \eqref{eq:singleton_first_superdiag} and \eqref{eq:singleton_second_zero} we may assume that $u=v=t$ for some nonzero functional $t:S\to \F$.
    In this case the functionals $\chi_1,\chi_2,\chi_3$ are proportional to $t$.

    \item The subalgebra $S$ contains a matrix $A$ whose first superdiagonal has nonzero entries at all positions except $(i,i+1)$ and such that
    \begin{equation}
    \label{eq:singleton_internal_rank_element}
        A^{n-3}\ne0,
        \qquad
        \operatorname{rank}A=n-2.
    \end{equation}
    The Jordan form of such a matrix consists of two blocks of sizes $n-2$ and $2$.
\end{enumerate}
\end{proposition}

We now turn to the abstract algebras to which the subalgebras $S$ are isomorphic in the general interior case, and introduce the notation for them that is used throughout the rest of the paper.

\begin{notation}
\label{notn:singleton_c}
Let $m=n-2\geq5$.
For $\alpha,\kappa,\delta\in \F$ we denote by $\mathcal C(\alpha,\kappa,\delta)$ the commutative algebra with basis $x,x^2,\ldots,x^{m-1},y,z$ and multiplication given by the equalities
\begin{equation}
\label{eq:singleton_c_table}
\begin{gathered}
    x^m=0,
    \qquad xy=z,
    \qquad x^2y=xz=z^2=0,\\
    y^2=\alpha x^{m-2}+\kappa x^{m-1}+\delta z,
    \qquad yz=\alpha x^{m-1}.
\end{gathered}
\end{equation}
\end{notation}

We establish the basic properties of these algebras.

\begin{lemma}
\label{lem:singleton_c_presentation}
The following assertions hold.
\begin{enumerate}
    \item The multiplication \eqref{eq:singleton_c_table} is associative for all $\alpha,\kappa,\delta\in\F$.
    \item The algebra $\mathcal C(\alpha,\kappa,\delta)$ is generated by the elements $x,y$ and is given, in the class of commutative associative algebras without identity, by the defining relations
    \begin{equation}
    \label{eq:singleton_c_presentation}
        x^m=0,
        \qquad
        x^2y=0,
        \qquad
        y^2=\alpha x^{m-2}+\kappa x^{m-1}+\delta xy.
    \end{equation}
    \item If elements $X,Y$ of some commutative associative algebra satisfy the relations \eqref{eq:singleton_c_presentation}, then the map $x\mapsto X$, $y\mapsto Y$ extends to an algebra homomorphism.
\end{enumerate}
\end{lemma}

\begin{proof}
1. It suffices to verify associativity on basis elements.
The only nonzero products of three basis elements are the powers of $x$ and the products $xy^2=\alpha x^{m-1}$ and $y^3=\alpha\delta x^{m-1}$, and they do not depend on the placement of parentheses.

2. The relations \eqref{eq:singleton_c_presentation} imply all the equalities \eqref{eq:singleton_c_table} for $z=xy$ (for example, $yz=xy^2=\alpha x^{m-1}$), and hence the algebra given by the relations \eqref{eq:singleton_c_presentation} is linearly spanned by the elements $x,\ldots,x^{m-1},y,xy$ and has dimension at most $m+1$.
Since $\mathcal C(\alpha,\kappa,\delta)$ is generated by elements $x,y$ satisfying \eqref{eq:singleton_c_presentation} and $\dim_\F\mathcal C(\alpha,\kappa,\delta)=m+1$, these two algebras coincide.

3. The assertion follows from item~2.
\end{proof}

The following lemma describes the simplest invariants of the algebras $\mathcal C(\alpha,\kappa,\delta)$, which will be used repeatedly below.

\begin{lemma}
\label{lem:singleton_c_invariants}
Let $C=\mathcal C(\alpha,\kappa,\delta)$.
\begin{enumerate}
    \item We have $C^2=\langle x^2,\ldots,x^{m-1},z\rangle_\F$ and $C^k=\langle x^k,\ldots,x^{m-1}\rangle_\F$ for $k\geq3$.
    In particular, the nilpotency index of $C$ equals $m$.
    \item The annihilator $\operatorname{Ann}C$ equals $\langle x^{m-1}\rangle_\F$ for $\alpha\ne0$ and $\langle x^{m-1},z\rangle_\F$ for $\alpha=0$.
    \item Put $L=C/C^2$ and $M=C^2/C^3$, and for $\overline w\in L$ consider the linear map
    \[
        L_{\overline w}:L\longrightarrow M,
        \qquad
        \overline v\longmapsto\overline{wv}.
    \]
    In the bases $\overline x,\overline y$ of the space $L$ and $\overline{x^2},\overline z$ of the space $M$, for $\overline w=a\overline x+b\overline y$ the matrix of this map equals
    \begin{equation}
    \label{eq:singleton_c_rank_matrix}
        [L_{\overline w}]
        =
        \begin{pmatrix}
            a&0\\
            b&a+\delta b
        \end{pmatrix}.
    \end{equation}
    If $\delta=0$, then there is exactly one one-dimensional subspace $L_0\subset L$ such that $\operatorname{rank}L_{\overline w}=1$ for all its nonzero elements, namely $L_0=\langle\overline y\rangle_\F$.
    If $\delta\ne0$, then there are exactly two such subspaces, namely $\langle\overline y\rangle_\F$ and $\langle-\delta\overline x+\overline y\rangle_\F$.
\end{enumerate}
In particular, if $\mathcal C(\alpha_1,\kappa_1,\delta_1)\simeq\mathcal C(\alpha_2,\kappa_2,\delta_2)$, then $\alpha_1=0$ if and only if $\alpha_2=0$, and $\delta_1=0$ if and only if $\delta_2=0$.
\end{lemma}

\begin{proof}
1. The assertion follows from the table \eqref{eq:singleton_c_table}.
Indeed, since $m-2\geq3$, we have $y^2\in\langle x^3,\ldots,x^{m-1},z\rangle_\F$, while the products $xz$ and $x^2y$ are zero and $yz=\alpha x^{m-1}$.

2. We write an element of the annihilator in the form $w=\sum_{r}c_rx^r+ay+bz$.
The equality $xw=0$ gives $a=0$ and $c_r=0$ for $r\leq m-2$, and then $yw=b\alpha x^{m-1}$.

3. The matrix \eqref{eq:singleton_c_rank_matrix} is obtained from the congruences $wx\equiv ax^2+bz$, $wy\equiv(a+\delta b)z\pmod{C^3}$.
Its determinant equals $a(a+\delta b)$, and its rank is zero only for $a=b=0$, which yields the description of the subspaces $L_0$.
The last assertion of the lemma follows from the fact that the powers of the algebra, the dimension of the annihilator, and the number of subspaces $L_0$ are preserved under isomorphism.
\end{proof}

The central result of \cite{POMI2026} is that in the Jordan basis of the matrix $A$ from Proposition~\ref{prop:singleton_internal_uv} the subalgebra $S$ acquires the multiplication table \eqref{eq:singleton_c_table}.

\begin{proposition}[{\cite[Proposition~3]{POMI2026}}]
\label{prop:singleton_jordan_abstract_table}
Let $n\geq7$, $3\leq i\leq n-3$, let conditions \eqref{eq:singleton_first_superdiag}, \eqref{eq:singleton_second_zero} be satisfied, and let $A\in S$ be the matrix from item~3 of Proposition~\ref{prop:singleton_internal_uv}.
Then $\dim_\F S=n-1$, and there exist $Y,Z\in S$ and $\alpha,\kappa,\delta\in\F$ such that the map $x\mapsto A$, $y\mapsto Y$, $z\mapsto Z$ defines an isomorphism $\mathcal C(\alpha,\kappa,\delta)\simeq S$.
\end{proposition}

The parameters $\alpha,\kappa,\delta$ are, in general, not uniquely determined by the subalgebra $S$, but by Lemma~\ref{lem:singleton_c_invariants} the conditions $\alpha=0$ and $\delta=0$ do not depend on the choice of the isomorphism.
Explicit matrix representatives of the algebras $\mathcal C(\alpha,\kappa,\delta)$ are provided by the regular representation.

\begin{proposition}
\label{prop:singleton_regular_representation}
Let $B=\F\mathbf 1\oplus\mathcal C(\alpha,\kappa,\delta)$, where $\mathbf 1$ is the identity of the algebra $B$, and let
\[
    \Lambda:\mathcal C(\alpha,\kappa,\delta)\longrightarrow
    \operatorname{End}_\F(B),
    \qquad
    \Lambda(c)w=cw,
    \qquad c\in\mathcal C(\alpha,\kappa,\delta),\ w\in B,
\]
be the regular representation of the algebra $\mathcal C(\alpha,\kappa,\delta)$.
In the basis
\begin{equation}
\label{eq:singleton_regular_basis}
    x^{m-1},x^{m-2},\ldots,x^2,z,x,y,\mathbf 1
\end{equation}
the matrices $U=\Lambda(x)$ and $V=\Lambda(y)$ have the form
\begin{equation}
\label{eq:singleton_regular_u}
    U=
    \sum_{j=2}^{n-4}E_{j-1,j}
    +E_{n-4,n-2}
    +E_{n-3,n-1}
    +E_{n-2,n},
\end{equation}
\begin{equation}
\label{eq:singleton_regular_v}
\begin{aligned}
    V={}&\alpha E_{1,n-3}+E_{n-3,n-2}
    +\kappa E_{1,n-1}+\alpha E_{2,n-1}\\
    &+\delta E_{n-3,n-1}+E_{n-1,n}.
\end{aligned}
\end{equation}
The subalgebra
\begin{equation}
\label{eq:singleton_regular_r}
    \mathcal R(\alpha,\kappa,\delta)
    =\langle U,U^2,\ldots,U^{n-3},V,UV\rangle_\F\subseteq N_n(\F)
\end{equation}
is isomorphic to $\mathcal C(\alpha,\kappa,\delta)$ and is a maximal commutative nilpotent subalgebra of $M_n(\F)$ of nilpotency index $n-2$.
\end{proposition}

\begin{proof}
In the basis \eqref{eq:singleton_regular_basis}, multiplication by $x$ acts as
\[
    x^{m-2}\mapsto x^{m-1},\ \ldots,\ x^2\mapsto x^3,
    \qquad
    x\mapsto x^2,
    \qquad
    y\mapsto z,
    \qquad
    \mathbf 1\mapsto x,
\]
and $z$ and $x^{m-1}$ are mapped to zero.
This gives formula \eqref{eq:singleton_regular_u}.
Similarly, it follows from \eqref{eq:singleton_c_table} that multiplication by $y$ annihilates $x^2,\ldots,x^{m-1}$ and that $z\mapsto\alpha x^{m-1}$, $x\mapsto z$,
\[
    y\mapsto
    \alpha x^{m-2}+\kappa x^{m-1}+\delta z,
    \qquad
    \mathbf 1\mapsto y,
\]
which gives \eqref{eq:singleton_regular_v}.
The representation $\Lambda$ is faithful because $B$ contains an identity.
Therefore, the image of $\Lambda$ coincides with the subalgebra \eqref{eq:singleton_regular_r}, and the multiplication table of its basis elements coincides with \eqref{eq:singleton_c_table}.
Consequently, $\mathcal R(\alpha,\kappa,\delta)\simeq\mathcal C(\alpha,\kappa,\delta)$, and by Lemma~\ref{lem:singleton_c_invariants} the nilpotency index of $\mathcal R(\alpha,\kappa,\delta)$ equals $m=n-2$.

It remains to verify maximality (see also \cite[Chap.~2, \S~7, Theorems~11,~12]{Suprunenko2003}).
The centralizer of the regular representation of the algebra $B$ with identity coincides with this representation itself because $B$ is commutative.
Indeed, if an operator $\sigma$ commutes with all multiplications, then $\sigma(w)=\sigma(w\mathbf 1)=w\sigma(\mathbf 1)$ for every $w\in B$.
Consequently,
\[
    C_{M_n(\F)}\bigl(\mathcal R(\alpha,\kappa,\delta)\bigr)
    =C_{M_n(\F)}\bigl(\F E\oplus\mathcal R(\alpha,\kappa,\delta)\bigr)
    =\F E\oplus\mathcal R(\alpha,\kappa,\delta).
\]
If $c\in \F^*$ and $X\in\mathcal R(\alpha,\kappa,\delta)$, then $cE+X$ is invertible because $X$ is nilpotent.
Hence, the nilpotent elements of the last centralizer are exactly the elements of $\mathcal R(\alpha,\kappa,\delta)$.
This implies its maximality among the commutative nilpotent subalgebras of $M_n(\F)$.
\end{proof}

Note that $UV=\Lambda(z)=\alpha E_{1,n-1}+E_{n-3,n}$, and that the first superdiagonal of a general element of the subalgebra $\mathcal R(\alpha,\kappa,\delta)$ is determined only by the coefficients of $U$ and $V$.
In particular, $I(\mathcal R(\alpha,\kappa,\delta))=\{n-4,n-2\}$, so the representation \eqref{eq:singleton_regular_r} itself is not a singleton one.

The Kravchuk signature makes it possible to determine to which of the representatives $\mathcal R(\alpha,\kappa,\delta)$, $\varphi(\mathcal R(\alpha,\kappa,\delta))$ a subalgebra isomorphic to $\mathcal C(\alpha,\kappa,\delta)$ is conjugate.

\begin{corollary}
\label{cons:regular_signature}
The Kravchuk signature of the subalgebra $\mathcal R(\alpha,\kappa,\delta)$ equals $(1,n-2,1)$ for $\alpha\ne0$ and $(1,n-3,2)$ for $\alpha=0$.
The signature of $\varphi(\mathcal R(0,\kappa,\delta))$ equals $(2,n-3,1)$.
A maximal commutative nilpotent subalgebra $S\subseteq M_n(\F)$ isomorphic to $\mathcal C(\alpha,\kappa,\delta)$ is conjugate to $\mathcal R(\alpha,\kappa,\delta)$ if the first entry of its signature equals $1$, and is conjugate to $\varphi(\mathcal R(\alpha,\kappa,\delta))$ if the third entry of its signature equals $1$.
In particular, $\varphi(\mathcal R(\alpha,\kappa,\delta))\sim\mathcal R(\alpha,\kappa,\delta)$ for $\alpha\ne0$.
\end{corollary}

\begin{proof}
For the regular representation we have
\[
    \mathcal R(\alpha,\kappa,\delta)\F^n=\mathcal C(\alpha,\kappa,\delta)B=\mathcal C(\alpha,\kappa,\delta).
\]
This subspace has codimension $1$ in $B$, and hence the first entry of the signature equals $1$.
By Lemma~\ref{lem:singleton_c_invariants}, the annihilator of $\mathcal C(\alpha,\kappa,\delta)$ is one-dimensional for $\alpha\ne0$ and two-dimensional for $\alpha=0$, which by item~1 of Theorem~\ref{thm:kravchuk} gives the third entry of the signature.
By item~2 of the same theorem, the antiautomorphism $\varphi$ interchanges the first and third entries of the signature.

Let $S\simeq\mathcal C(\alpha,\kappa,\delta)$.
If the first entry of the signature of $S$ equals $1$, then by item~3 of Theorem~\ref{thm:kravchuk} the subalgebra $S$ is conjugate to its regular representation and hence to the subalgebra $\mathcal R(\alpha,\kappa,\delta)$.
If the third entry of the signature of $S$ equals $1$, then the first entry of the signature of $\varphi(S)\simeq S$ equals $1$, and therefore $\varphi(S)\sim\mathcal R(\alpha,\kappa,\delta)$ and $S\sim\varphi(\mathcal R(\alpha,\kappa,\delta))$.
The last assertion is obtained by applying what has been proved to $S=\varphi(\mathcal R(\alpha,\kappa,\delta))$, whose signature for $\alpha\ne0$ equals $(1,n-2,1)$.
\end{proof}

We collect the above in a single statement.

\begin{theorem}
\label{thm:POMI2026_main}
Let $n\geq7$, and let $S\subseteq M_n(\F)$ be a maximal commutative nilpotent subalgebra of nilpotency index $n-2$ that is conjugate to some subalgebra $S'\subseteq N_n(\F)$ with $I(S')=\{i\}$, where $3\leq i\leq n-3$.
Then $\dim_\F S=n-1$, and there exist $\alpha,\kappa,\delta\in\F$ such that $S\simeq\mathcal C(\alpha,\kappa,\delta)$, where the condition $\alpha=0$ does not depend on the choice of the isomorphism.
If $\alpha\ne0$, then the Kravchuk signature of $S$ equals $(1,n-2,1)$ and $S\sim\mathcal R(\alpha,\kappa,\delta)\sim\varphi(\mathcal R(\alpha,\kappa,\delta))$.
If $\alpha=0$, then the Kravchuk signature of $S$ equals $(1,n-3,2)$ or $(2,n-3,1)$, and $S\sim\mathcal R(0,\kappa,\delta)$ or $S\sim\varphi(\mathcal R(0,\kappa,\delta))$, respectively.
\end{theorem}

\begin{proof}
The Kravchuk signature, the dimension, and the isomorphism class do not change under conjugation, so we may assume that $S\subseteq N_n(\F)$ and $I(S)=\{i\}$, and by Lemma~\ref{lem:singleton_normalization} we may also assume that conditions \eqref{eq:singleton_first_superdiag} and \eqref{eq:singleton_second_zero} are satisfied.
By Proposition~\ref{prop:singleton_jordan_abstract_table} we have $\dim_\F S=n-1$ and $S\simeq\mathcal C(\alpha,\kappa,\delta)$ for some $\alpha,\kappa,\delta\in\F$, and the independence of the condition $\alpha=0$ from the choice of the isomorphism was established in Lemma~\ref{lem:singleton_c_invariants}.

Let $(\nu,\,n-\nu-\mu,\,\mu)$ be the Kravchuk signature of the subalgebra $S$.
By item~1 of Theorem~\ref{thm:kravchuk} and Lemma~\ref{lem:singleton_c_invariants} we have $\nu\mu=\dim_\F\operatorname{Ann}S=1$ for $\alpha\ne0$ and $\nu\mu=2$ for $\alpha=0$.
In the first case $\nu=\mu=1$, and the signature equals $(1,n-2,1)$.
In the second case one of the numbers $\nu,\mu$ equals $1$ and the other equals $2$, and the signature equals $(1,n-3,2)$ or $(2,n-3,1)$.
The remaining assertions follow from Corollary~\ref{cons:regular_signature}.
\end{proof}

\section{Classification of the algebras \texorpdfstring{$\mathcal C(\alpha,\kappa,\delta)$}{C(alpha,kappa,delta)}}
\label{sec:classification}
In this section the algebras $\mathcal C(\alpha,\kappa,\delta)$ are classified up to isomorphism.
By Lemma~\ref{lem:singleton_c_invariants} the conditions $\alpha=0$ and $\delta=0$ are invariants, so the classification splits into the cases determined by these conditions.

\begin{proposition}
\label{prop:singleton_c_alpha_zero}
Let $\alpha=0$.
Then the following assertions hold.
\begin{enumerate}
    \item If $\delta\ne0$, then $\mathcal C(0,\kappa,\delta)\simeq\mathcal C(0,0,1)$ for every $\kappa\in \F$.
    \item Let $\delta=0$.
    Then $\mathcal C(0,0,0)$ is not isomorphic to any of the algebras $\mathcal C(0,\kappa,0)$, $\kappa\ne0$, and for $\kappa_1,\kappa_2\in \F^*$ we have
        \[
        \mathcal C(0,\kappa_1,0)
        \simeq
        \mathcal C(0,\kappa_2,0)
        \quad\Longleftrightarrow\quad
        \frac{\kappa_1}{\kappa_2}
        \in(\F^*)^{\gcd(2,n-3)}.
        \]
\end{enumerate}
\end{proposition}

\begin{proof}
1. Let $\delta\ne0$.
Put $y'=y+(\kappa/\delta)x^{m-2}$ and $z'=xy'=z+(\kappa/\delta)x^{m-1}$.
Since $yx^{m-2}=0$ and $x^{2m-4}=0$, we have $(y')^2=y^2=\delta z'$.
After the substitution $y''=\delta^{-1}y'$, $z''=\delta^{-1}z'$ we obtain $xy''=z''$ and $(y'')^2=z''$.
Consequently, $\mathcal C(0,\kappa,\delta) \simeq\mathcal C(0,0,1)$.

2. Let $\delta=0$, and let $\psi:\mathcal C(0,\kappa_1,0) \longrightarrow \mathcal C(0,\kappa_2,0)$ be an arbitrary isomorphism.
We denote by $x_j,y_j,z_j$ the standard generators of the algebra $C_j=\mathcal C(0,\kappa_j,0)$, $j=1,2$.
By Lemma~\ref{lem:singleton_c_invariants} the subspace $\langle\overline y_j\rangle_\F\subset C_j/C_j^2$ is determined by the intrinsic structure of the algebra, so we have the congruences
\begin{equation}
\label{eq:singleton_c_alpha_zero_isomorphism_first_layer}
\begin{aligned}
    \psi(x_1)&\equiv c x_2+e y_2\pmod{C_2^2},\\
    \psi(y_1)&\equiv d y_2\pmod{C_2^2},
\end{aligned}
\qquad
c,d\in \F^*,\ e\in \F.
\end{equation}
Put $X=\psi(x_1)$, $Y=\psi(y_1)$, and write
\[
    X=f(x_2)+ey_2+\rho z_2,
    \qquad
    Y=dy_2+g(x_2)+\sigma z_2,
\]
where $\rho,\sigma\in\F$, $f(x_2)=cx_2+\sum_{k=2}^{m-1} a_k x_2^{k}$, $a_k\in\F$, and $g(x_2)\in x_2^2\F[x_2]$.
The equality $x_1^2y_1=0$ gives $X^2Y=0$.
Since $\alpha=0$, the table \eqref{eq:singleton_c_table} implies that $X^2Y=f(x_2)^2g(x_2)$.
Since $f(x_2)^2=c^2x_2^2h(x_2)$ with $h(0)=1$, the element $h(x_2)$ is invertible in $\F[x_2]/(x_2^m)$.
Consequently, $x_2^2g(x_2)=0$, that is, $g(x_2)\in \langle x_2^{m-2},x_2^{m-1}\rangle_\F$.
Therefore, $Y^2=d^2\kappa_2x_2^{m-1}$.
On the other hand, $X^{m-1}=f(x_2)^{m-1}=c^{m-1}x_2^{m-1}$.
Applying $\psi$ to the equality $y_1^2=\kappa_1x_1^{m-1}$, we obtain
\begin{equation}
\label{eq:singleton_c_kappa_transform}
    d^2\kappa_2=c^{m-1}\kappa_1.
\end{equation}
This immediately implies that $\kappa_1=0$ if and only if $\kappa_2=0$.
If $\kappa_1,\kappa_2\ne0$, then \eqref{eq:singleton_c_kappa_transform} is equivalent to the condition
\[
    \frac{\kappa_1}{\kappa_2}
    \in(\F^*)^2(\F^*)^{m-1}
    =(\F^*)^{\gcd(2,m-1)}
    =(\F^*)^{\gcd(2,n-3)}.
\]
Conversely, if this condition is satisfied, then there exist $c,d\in \F^*$ such that $d^2\kappa_2=c^{m-1}\kappa_1$, and the map
\[
    x_1\longmapsto cx_2,
    \qquad
    y_1\longmapsto dy_2,
    \qquad
    z_1\longmapsto cd\,z_2
\]
defines an isomorphism of the corresponding algebras.
\end{proof}

\begin{proposition}
\label{prop:singleton_c_alpha_nonzero}
Consider the algebras $\mathcal C(\alpha,\kappa,\delta)$ with $\alpha\in \F^*$.
Then the following assertions hold.
\begin{enumerate}
    \item Let $\delta=0$.
    If $\operatorname{char}\F\ne2$ or $n$ is odd, then $\mathcal C(\alpha,\kappa,0)\simeq\mathcal C(\alpha,0,0)$, and for $\alpha_1,\alpha_2\in \F^*$
    \begin{equation}
    \label{eq:singleton_c_alpha_delta_zero_equivalence}
        \mathcal C(\alpha_1,0,0)
        \simeq
        \mathcal C(\alpha_2,0,0)
        \quad\Longleftrightarrow\quad
        \frac{\alpha_1}{\alpha_2}
        \in(\F^*)^{\gcd(2,n-4)}.
    \end{equation}
    If $\operatorname{char}\F=2$ and $n\equiv0\pmod 2$, then
    \begin{equation}
    \label{eq:singleton_c_alpha_delta_zero_char2_equivalence}
    \begin{aligned}
        &\mathcal C(\alpha_1,\kappa_1,0)
        \simeq
        \mathcal C(\alpha_2,\kappa_2,0)\\
        &\quad\Longleftrightarrow\quad
        \frac{\alpha_1}{\alpha_2}\in(\F^*)^2
        \quad\text{and}\quad
        (\kappa_1=0\Longleftrightarrow\kappa_2=0).
    \end{aligned}
    \end{equation}

    \item Let $\delta_1,\delta_2\in \F^*$ and $\alpha_1,\alpha_2\in \F^*$.
    Put
    \[
        \tau_j=\frac{\alpha_j}{\delta_j^2},
        \qquad j=1,2.
    \]
    Then for all $\kappa_1,\kappa_2\in \F$
    \begin{equation}
    \label{eq:singleton_c_alpha_delta_nonzero_equivalence}
    \begin{aligned}
        &\mathcal C(\alpha_1,\kappa_1,\delta_1)
        \simeq
        \mathcal C(\alpha_2,\kappa_2,\delta_2)
        \quad\Longleftrightarrow\quad
        \frac{\tau_1}{\tau_2}
        \in(\F^*)^{\gcd(3,n)}.
    \end{aligned}
    \end{equation}
\end{enumerate}
\end{proposition}

\begin{proof}
Throughout the proof, $x_j,y_j,z_j$ denote the standard generators of the algebra $C_j=\mathcal C(\alpha_j,\kappa_j,\delta_j)$, $j=1,2$.

1. Consider the case $\delta=0$.
Two changes of generators leave the coefficient $\alpha$ unchanged and allow us to modify $\kappa$ as follows.
The substitution $y'=y+sz$ gives $\kappa'=\kappa+2s\alpha$, and the substitution $x'=x+rx^2$ gives $\kappa'=\kappa-(m-2)r\alpha$.
If $\operatorname{char}\F\ne2$, the first substitution allows us to obtain $\kappa'=0$.
If $\operatorname{char}\F=2$ and $n$ is odd, then $m-2=n-4$ is odd, and the second substitution yields the same result.

Now consider an arbitrary isomorphism
\[
    \psi:\mathcal C(\alpha_1,0,0)
    \longrightarrow
    \mathcal C(\alpha_2,0,0).
\]
By Lemma~\ref{lem:singleton_c_invariants} the subspace $\langle\overline y_j\rangle_\F\subset C_j/C_j^2$ is determined by the intrinsic structure of the algebra.
Therefore, setting $X=\psi(x_1)$ and $Y=\psi(y_1)$, we can write
\begin{equation}
\label{eq:singleton_c_alpha_delta_zero_first_layer}
\begin{aligned}
    X&\equiv c x_2+e y_2\pmod{C_2^2},\\
    Y&\equiv d y_2\pmod{C_2^2},
\end{aligned}
\qquad c,d\in \F^*,\ e\in \F.
\end{equation}
We write the expansion in more detail as
\[
    X=f(x_2)+e y_2+\rho z_2, \qquad Y=d y_2+g(x_2)+\sigma z_2,
\]
where $f(x_2)=cx_2+\cdots$ and $g(x_2)\in x_2^2\F[x_2]$.
The equality $X^2Y=0$ gives $f(x_2)^2g(x_2)+2ecd\,\alpha_2x_2^{m-1}=0$.
Since
\[
f(x_2)^2=x_2^2h(x_2), \qquad h(0)=c^2\ne0,
\]
the element $h(x_2)$ is invertible in $\F[x_2]/(x_2^m)$, and hence $g(x_2)\in \langle x_2^{m-3},x_2^{m-2},x_2^{m-1}\rangle_\F$.
This suffices to compare the coefficients of $x_2^{m-2}$ in the equality $Y^2=\alpha_1X^{m-2}$ modulo $\langle x_2^{m-1}\rangle_\F$.
We obtain
\begin{equation}
\label{eq:singleton_c_alpha_scale_delta_zero}
    d^2\alpha_2=c^{m-2}\alpha_1.
\end{equation}
Consequently,
\[
    \frac{\alpha_1}{\alpha_2}
    \in(\F^*)^2(\F^*)^{m-2}
    =(\F^*)^{\gcd(2,m-2)}
    =(\F^*)^{\gcd(2,n-4)}.
\]
Conversely, if this condition is satisfied, we can choose $c,d\in \F^*$ satisfying \eqref{eq:singleton_c_alpha_scale_delta_zero}.
Then $x_1\mapsto cx_2$, $y_1\mapsto dy_2$ defines an isomorphism.
This proves \eqref{eq:singleton_c_alpha_delta_zero_equivalence}.

It remains, in the case $\delta=0$, to consider $\operatorname{char}\F=2$, $n\equiv0\pmod2$.
Then $m$ is even.
Let $\psi:\mathcal C(\alpha_1,\kappa_1,0) \longrightarrow \mathcal C(\alpha_2,\kappa_2,0)$ be an arbitrary isomorphism, and let $X,Y$ be defined as above.
In characteristic $2$ the equality $X^2Y=0$ takes the form $f(x_2)^2g(x_2)=0$, whence $g(x_2)\in\langle x_2^{m-2},x_2^{m-1}\rangle_\F$ and $Y^2=d^2y_2^2+g(x_2)^2=d^2\alpha_2x_2^{m-2} +d^2\kappa_2x_2^{m-1}$.
Since $m$ is even, arbitrary higher-order terms in $X$ do not affect its last two nonzero powers, and $X^{m-2}=c^{m-2}x_2^{m-2}$, $X^{m-1}=c^{m-1}x_2^{m-1}$.
Applying $\psi$ to the equality $y_1^2=\alpha_1x_1^{m-2}+\kappa_1x_1^{m-1}$, we obtain
\begin{equation}
\label{eq:singleton_c_alpha_kappa_char2_transform}
    d^2\alpha_2=c^{m-2}\alpha_1,
    \qquad
    d^2\kappa_2=c^{m-1}\kappa_1.
\end{equation}
The first equality implies that $\alpha_1/\alpha_2\in(\F^*)^2$ because $m-2$ is even.
The second one implies that $\kappa_1=0$ if and only if $\kappa_2=0$.
If $\kappa_1,\kappa_2\ne0$, then after dividing the two equalities \eqref{eq:singleton_c_alpha_kappa_char2_transform} we see that the coefficient $c$ is determined by the equality
\[
    c=\frac{\alpha_1\kappa_2}{\kappa_1\alpha_2},
\]
and then the first equality determines $d$ precisely under the condition $\alpha_1/\alpha_2\in(\F^*)^2$.
The second equality is then satisfied automatically.
If $\kappa_1=\kappa_2=0$, we put $c=1$ and choose $d$ from the first equality.
In both cases the map $x_1\mapsto cx_2$, $y_1\mapsto dy_2$ defines an isomorphism, which proves sufficiency.
This proves \eqref{eq:singleton_c_alpha_delta_zero_char2_equivalence}.

2. We pass to the case $\delta\ne0$.
The substitution
\[
    y'=y+\frac{\kappa}{\delta}x^{m-2},
    \qquad
    z'=xy'=z+\frac{\kappa}{\delta}x^{m-1}
\]
gives $(y')^2=\alpha x^{m-2}+\delta z'$.
Therefore, in what follows we assume that $\kappa_1=\kappa_2=0$.
Consider an isomorphism
\[
    \psi:\mathcal C(\alpha_1,0,\delta_1)
    \longrightarrow
    \mathcal C(\alpha_2,0,\delta_2)
\]
and put $X=\psi(x_1)$, $Y=\psi(y_1)$.
We write $X\equiv c x_2+e y_2\pmod{C_2^2}$.
Then $c\ne0$.
Indeed, if $c=0$, then the table \eqref{eq:singleton_c_table} implies that $X^3\in C_2^4$, whereas $x_1^3\notin C_1^4$ by Lemma~\ref{lem:singleton_c_invariants}.
We also write $Y\equiv f x_2+d y_2\pmod{C_2^2}$.
The equality $X^2Y=0$ modulo $C_2^4$ implies that $c^2f\,x_2^3=0$, whence $f=0$ and $d\ne0$.
Put $q=c+\delta_2e$.
Since $z_1=x_1y_1\notin C_1^3$, we have $q\ne0$.
Comparing coefficients in the congruence $y_1^2\equiv\delta_1z_1\pmod{C_1^3}$, we obtain
\begin{equation}
\label{eq:singleton_c_delta_transform}
    \delta_1=\frac{d\delta_2}{q}.
\end{equation}
We refine the expansions of the images of the generators.
Let $X=F(x_2)+ey_2+\rho z_2$ and $Y=dy_2+g(x_2)+\sigma z_2$, where $F(x_2)=cx_2+\cdots$ and $g(x_2)\in x_2^2\F[x_2]$.
Since $\kappa_2=0$, the table \eqref{eq:singleton_c_table} gives
\[
    X^2Y=F(x_2)^2g(x_2)
         +\alpha_2de(2c+\delta_2e)x_2^{m-1}=0.
\]
Since $F(x_2)^2=x_2^2h(x_2)$, where $h(0)=c^2\ne0$, the element $h(x_2)$ is invertible in $\F[x_2]/(x_2^m)$.
Consequently, $g(x_2)\in\langle x_2^{m-3},x_2^{m-2},x_2^{m-1}\rangle_\F$ and
\[
    Y^2=d^2y_2^2+g(x_2)^2+2d\sigma\alpha_2x_2^{m-1}.
\]
The last two terms vanish after multiplication by $X$.
Indeed, $Xx_2^{m-1}=0$, and $Xg(x_2)^2=0$ in view of the inequality $1+2(m-3)\geq m$ and the equalities $y_2x_2^r=z_2x_2^r=0$ for $r\geq2$.
Thus,
\[
    XY^2=\alpha_2d^2(c+\delta_2e)x_2^{m-1}
         =\alpha_2d^2q\,x_2^{m-1}.
\]
In addition, for $m\geq5$ the multiplication table gives $X^{m-1}=c^{m-1}x_2^{m-1}$.
Now, applying $\psi$ to the relation $y_1z_1=\alpha_1x_1^{m-1}$ and taking into account that $\psi(z_1)=XY$, we obtain
\begin{equation}
\label{eq:singleton_c_alpha_transform_delta_nonzero}
    \alpha_1
    =\alpha_2\frac{d^2q}{c^{m-1}}.
\end{equation}
Consequently, for $\tau_j=\alpha_j/\delta_j^2$ we have
\[
    \frac{\tau_1}{\tau_2}
    =\frac{q^3}{c^{m-1}}.
\]
Therefore,
\[
    \frac{\tau_1}{\tau_2}
    \in(\F^*)^3(\F^*)^{m-1}
    =(\F^*)^{\gcd(3,m-1)}
    =(\F^*)^{\gcd(3,n)}.
\]

We prove the converse.
Let the last condition be satisfied.
Then there exist $c,q\in \F^*$ such that $\tau_1/\tau_2=q^3/c^{m-1}$.
Put
\[
    d=\frac{\delta_1q}{\delta_2},
    \qquad
    e=\frac{q-c}{\delta_2},
    \qquad
    A_0=e(2c+e\delta_2),
    \qquad
    r=-\frac{\alpha_2dA_0}{c^2}.
\]
In the algebra $\mathcal C(\alpha_2,0,\delta_2)$ we define $X=cx_2+ey_2$ and $Y=dy_2+r x_2^{m-3}+s x_2^{m-2}$, where $s\in \F$ will be chosen below.
The multiplication table immediately gives
\[
    X^2Y
    =\bigl(c^2r+\alpha_2dA_0\bigr)x_2^{m-1}=0.
\]
In addition,
\[
    XY=dqz_2
       -\frac{e d\alpha_2q}{c}x_2^{m-2}
       +csx_2^{m-1}.
\]
The equalities \eqref{eq:singleton_c_delta_transform} and \eqref{eq:singleton_c_alpha_transform_delta_nonzero} hold by construction.
Therefore, in the difference $Y^2-\alpha_1X^{m-2}-\delta_1XY$ the coefficients of $z_2$ and $x_2^{m-2}$ are zero.
Only the coefficient of $x_2^{m-1}$ remains.
It has the form $\Theta-\delta_1cs$, where
\[
    \Theta=
    \begin{cases}
        0,&m\geq6,\\
        r^2-\alpha_1\alpha_2e^2(3c+e\delta_2),&m=5.
    \end{cases}
\]
In the latter case we use the equalities
\[
\begin{aligned}
    Y^2&=d^2\alpha_2x_2^3+r^2x_2^4+d^2\delta_2z_2,\\
    X^3&=c^3x_2^3+\alpha_2e^2(3c+e\delta_2)x_2^4.
\end{aligned}
\]
Since $\delta_1c\ne0$, the choice $s=\Theta/(\delta_1c)$ makes this difference vanish.
Thus, $X,Y$ satisfy the defining relations \eqref{eq:singleton_c_presentation} of the algebra $\mathcal C(\alpha_1,0,\delta_1)$ (the equality $X^m=0$ holds because $X\in C_2$), and by Lemma~\ref{lem:singleton_c_presentation} the map $x_1\mapsto X$, $y_1\mapsto Y$ extends to a homomorphism $\mathcal C(\alpha_1,0,\delta_1)\to\mathcal C(\alpha_2,0,\delta_2)$.
Since $X\equiv cx_2+ey_2$, $Y\equiv dy_2\pmod{C_2^2}$ and $cd\ne0$, the images of the elements $X,Y$ span the space $C_2/C_2^2$.
We show that $X,Y$ then generate the algebra $C_2$.
Let $C'$ be the subalgebra generated by $X$ and $Y$.
Then $C_2=C'+C_2^2$, and hence $C_2^k\subseteq C'+C_2^{k+1}$ for every $k\geq1$, because in a product of $k$ elements of the form $c'+d$, where $c'\in C'$ and $d\in C_2^2$, all terms except the product of elements of $C'$ lie in $C_2^{k+1}$.
Hence, $C_2=C'+C_2^2=C'+C_2^3=\ldots=C'+C_2^m=C'$, since $C_2^m=(0)$.
Consequently, the homomorphism constructed above is surjective and, since the dimensions are equal, is an isomorphism.
This proves \eqref{eq:singleton_c_alpha_delta_nonzero_equivalence}.
\end{proof}

\section{Strictly upper triangular realizations for \texorpdfstring{$n\geq7$}{n >= 7}}
\label{sec:realizations}
The set $I(\mathcal R(\alpha,\kappa,\delta))=\{n-4,n-2\}$ is not a singleton.
In this section we determine which algebras $\mathcal C(\alpha,\kappa,\delta)$ admit strictly upper triangular realizations with a given singleton set $I(S)$ and a given type.
It is convenient to describe the strictly upper triangular realizations of the regular representation in the language of chains of ideals.

\begin{lemma}
\label{lem:ideal_flags}
Let $\mathcal C$ be a commutative nilpotent algebra of dimension $n-1$, let $B=\F\mathbf 1\oplus\mathcal C$, and let $\Lambda$ be the regular representation of $\mathcal C$ on $B$.
\begin{enumerate}
    \item Let
    \begin{equation}
    \label{eq:ideal_flag}
        0=V_0\subset V_1\subset\cdots\subset V_n=B,
        \qquad \dim_\F V_j=j,
    \end{equation}
    be a chain of ideals of the algebra $B$, and let a basis $e_1,\ldots,e_n$ of the space $B$ be chosen so that $V_j=\langle e_1,\ldots,e_j\rangle_\F$.
    Then the subalgebra $S\subseteq M_n(\F)$ consisting of the matrices of the operators $\Lambda(c)$, $c\in\mathcal C$, in this basis lies in $N_n(\F)$, and
    \begin{equation}
    \label{eq:ideal_flag_criterion}
        j\in I(S)
        \quad\Longleftrightarrow\quad
        \mathcal CV_{j+1}\subseteq V_{j-1},
        \qquad 1\leq j\leq n-1.
    \end{equation}
    \item Conversely, if a subalgebra $S\subseteq N_n(\F)$ is conjugate in $M_n(\F)$ to the regular representation of the algebra $\mathcal C$, then it is obtained in this way from some chain of ideals \eqref{eq:ideal_flag}.
\end{enumerate}
\end{lemma}

\begin{proof}
1. Since $V_j$ is an ideal and $V_j/V_{j-1}$ is one-dimensional, the nilpotent algebra $\mathcal C$ acts on $V_j/V_{j-1}$ by zero, that is, $\mathcal CV_j\subseteq V_{j-1}$.
This means that the matrices in $S$ are strictly upper triangular.
The entry of the matrix of the operator $\Lambda(c)$ at the position $(j,j+1)$ equals the coefficient of $e_j$ in the expansion of $ce_{j+1}$ with respect to the basis, and since $ce_{j+1}\in V_j$, it is zero if and only if $ce_{j+1}\in V_{j-1}$.
Taking into account the inclusion $\mathcal CV_j\subseteq V_{j-1}$, we obtain \eqref{eq:ideal_flag_criterion}.

2. Let $S=\{T^{-1}\Lambda(c)T\mid c\in\mathcal C\}$, where the operators $\Lambda(c)$ are written in some basis of the space $B$ that identifies $B$ with $\F^n$.
We denote by $V_j$ the linear span of the first $j$ columns of the matrix $T$.
Since the matrices in $S$ are upper triangular, the subspaces $V_j$ are invariant under all operators $\Lambda(c)$ and are therefore ideals of $B$.
The columns of the matrix $T$ form a basis compatible with the chain $V_j$, and in this basis the operators $\Lambda(c)$ have the matrices $T^{-1}\Lambda(c)T$.
\end{proof}

\begin{proposition}
\label{prop:singleton_c_realizations}
Let $m=n-2$ and $n\geq7$.
\begin{enumerate}
    \item If $\alpha\delta\ne0$, then the algebra $\mathcal C(\alpha,\kappa,\delta)$ has a maximal strictly upper triangular representation $S\subseteq N_n(\F)$ for which $I(S)=\{3\}$.
    This representation is of independent type.

    \item Let $\delta=0$ and $3\leq i\leq n-4$, where $\alpha=0$ if $i=3$.
    Then the algebra $\mathcal C(\alpha,\kappa,0)$ has a maximal strictly upper triangular representation $S\subseteq N_n(\F)$ such that $I(S)=\{i\}$.
    This representation is of dependent type.

    \item The algebra $\mathcal C(0,0,1)$ has a maximal strictly upper triangular representation $S\sim\mathcal R(0,0,1)$ with $I(S)=\{n-3\}$, and the subalgebra $\varphi(S)\sim\varphi(\mathcal R(0,0,1))$ satisfies $I(\varphi(S))=\{3\}$.
    Both representations are of independent type.
\end{enumerate}
\end{proposition}

\begin{proof}
1. In view of the proof of Proposition~\ref{prop:singleton_c_alpha_nonzero}, for $\delta\ne0$ the substitution
\[
    y\longmapsto y+\frac{\kappa}{\delta}x^{m-2}
\]
allows us to assume that $\kappa=0$.
We keep the notation $z=xy$.
Put $c=\alpha/\delta \in \F^*$.
Consider the regular representation $\Lambda$ of the algebra $\mathcal C(\alpha,0,\delta)$ on $B=\F\mathbf 1\oplus\mathcal C(\alpha,0,\delta)$ and choose in $B$ the ordered basis
\[
\begin{aligned}
    &e_1 = x^{m-1}, && e_2 = z+c x^{m-2},\\
    &e_3 = y+c x^{m-3}, && e_j = x^{m+2-j},\quad 4\leq j\leq m+1,\\
    &e_{m+2} = \mathbf 1.
\end{aligned}
\]
Since $m\geq5$, we have $m-3\geq2$ and, consequently, $yx^{m-3}=0$.
Multiplication by $x$ is given by the equalities
\[
    xe_2=ce_1,
    \quad
    xe_3=e_2,
    \quad
    xe_4=e_1,
    \quad
    xe_j=e_{j-1}\ (5\leq j\leq m+2).
\]
Therefore, the matrix of the operator $\Lambda(x)$ is strictly upper triangular, and its first superdiagonal has the form $(c,1,0,1,\ldots,1)$.
Further, $ye_2=\alpha e_1$ and $ye_3=\delta e_2$, while for $4\leq j\leq m$ we have $ye_j=0$.
In addition, $ye_{m+1}=z=e_2-ce_4$ and $ye_{m+2}=y=e_3-ce_5$.
Consequently, the matrix of the operator $\Lambda(y)$ is also strictly upper triangular, and its first superdiagonal equals $(\alpha,\delta,0,\ldots,0)$.
If $w=ax+by+w'$, $w'\in\mathcal C(\alpha,0,\delta)^2$, then the operator $\Lambda(w')$ has zero first superdiagonal, and hence the first superdiagonal of $\Lambda(w)$ equals
\begin{equation}
\label{eq:singleton_i3_first_superdiag_c}
    \bigl(c(a+\delta b),\ a+\delta b,\ 0,\
    \underbrace{a,\ldots,a}_{n-4}\bigr).
\end{equation}
Since $c\delta\ne0$, the functionals $a+\delta b$ and $a$ are linearly independent.
It follows from \eqref{eq:singleton_i3_first_superdiag_c} that the resulting subalgebra $S$ satisfies $I(S)=\{3\}$ and is of independent type.
The subalgebra $S$ is conjugate to $\mathcal R(\alpha,0,\delta)$, so its maximality follows from Proposition~\ref{prop:singleton_regular_representation}.

2. Let $\delta=0$, $3\leq i\leq n-4$, and put $k=m-i$.
Then $2\leq k\leq m-3$.
In the same regular representation we choose the basis
\begin{equation}
\label{eq:singleton_interior_regular_basis}
\begin{gathered}
    x^{m-1},x^{m-2},\ldots,x^{k+2},\quad
    x^{k+1}+z,\quad
    x^k+y,\\
    x^{k+1},x^k,x^{k-1},\ldots,x,\mathbf 1.
\end{gathered}
\end{equation}
The first $i-2$ elements form the initial part of the chain of powers of $x$.
For the next two elements we have $x(x^{k+1}+z)=x^{k+2}$ and $x(x^k+y)=x^{k+1}+z$, while $x\cdot x^{k+1}=x^{k+2}$.
After that the usual chain of powers of $x$ continues up to the equality $x\mathbf 1=x$.
Therefore, the first superdiagonal of the matrix of the operator $\Lambda(x)$ has the form
\begin{equation}
\label{eq:singleton_interior_first_superdiag_x}
    (\underbrace{1,\ldots,1}_{i-1},0,
    \underbrace{1,\ldots,1}_{n-i-1}).
\end{equation}

We verify that multiplication by $y$ does not contribute new entries to the first superdiagonal.
Since $k\geq2$, we have $yx^r=0$ for $r\geq2$.
In addition, $y(x^{k+1}+z)=\alpha x^{m-1}$ and $y(x^k+y)=\alpha x^{m-2}+\kappa x^{m-1}$.
For $i\geq4$ both elements belong to the linear span of the first $i-2$ elements of the basis \eqref{eq:singleton_interior_regular_basis}, whereas for $i=3$, in view of $\alpha=0$, they are equal to $0$ and $\kappa x^{m-1}$, which again gives no contribution to the first superdiagonal.
Finally, $yx=z=(x^{k+1}+z)-x^{k+1}$ and $y\mathbf 1=y=(x^k+y)-x^k$, where the right-hand sides of these two equalities contain the basis elements with indices $i-1,i+1$ and $i,i+2$, and the left-hand sides are the images of the basis elements with indices $n-1$ and $n$.
Since $i\leq n-4$, there is no contribution to the first superdiagonal.
Consequently, the matrix of the operator $\Lambda(y)$ is strictly upper triangular, and its first superdiagonal is zero.
The same is true for all elements of the square of the algebra.
From \eqref{eq:singleton_interior_first_superdiag_x} we obtain $I(S)=\{i\}$.
All nonzero functionals of the first superdiagonal coincide with the coefficient of $x$, so the representation is of dependent type.
Maximality again follows from Proposition~\ref{prop:singleton_regular_representation}.

3. Consider the regular representation $\Lambda$ of the algebra $\mathcal C(0,0,1)$ on $B=\F\mathbf 1\oplus\mathcal C(0,0,1)$ and choose the basis
\[
\begin{aligned}
    e_j &= x^{m-j}, \quad 1\le j\le m-3,\\
    e_{m-2} &= x^2-z,\quad
    e_{m-1} = x-y,\quad
    e_m = x^2,\quad
    e_{m+1} = x,\quad
    e_{m+2} = \mathbf 1.
\end{aligned}
\]
In this basis the matrices of the operators $\Lambda(x)$ and $\Lambda(y)$ are strictly upper triangular, and the first superdiagonal of $\Lambda(x)$ equals
\[
    (\underbrace{1,\ldots,1}_{m-2},0,1,1),
\]
where the zero stands at the position $m-1=n-3$.
Further, using $xy=y^2=z$ and $xz=yz=z^2=0$, we find that the first superdiagonal of $\Lambda(y)$ has the form
\[
    (\underbrace{0,\ldots,0}_{m-1},1,1).
\]
Therefore, for an element $ax+by+w'$, $w'\in\mathcal C(0,0,1)^2$, the first superdiagonal is given by the functional $a$ to the left of the zero position and by the functional $a+b$ to the right of it.
They are linearly independent, so $I(S)=\{n-3\}$ and $S$ is of independent type.
Maximality again follows from Proposition~\ref{prop:singleton_regular_representation}.
Applying $\varphi$ and \eqref{eq:phi_i}, we obtain the assertion for $\varphi(S)\sim\varphi(\mathcal R(0,0,1))$.
\end{proof}

The following statements relate the zero position $i$ and the type of the subalgebra $S$ to the parameters of the algebra $\mathcal C(\alpha,\kappa,\delta)$.
In them we assume that $S\subseteq N_n(\F)$, $I(S)=\{i\}$, and $S\simeq\mathcal C(\alpha,\kappa,\delta)$.
For $3\leq i\leq n-3$ such an isomorphism exists by Theorem~\ref{thm:POMI2026_main}, and by Lemma~\ref{lem:singleton_c_invariants} the conditions $\alpha=0$ and $\delta=0$ do not depend on its choice.

\begin{proposition}
\label{prop:singleton_i3_independent_c}
Let $n\geq7$, $I(S)=\{3\}$, let the subalgebra $S$ be of independent type, and let $S\simeq\mathcal C(\alpha,\kappa,\delta)$.
Then $\delta\ne0$.
If $\alpha\ne0$, then the Kravchuk signature of $S$ equals $(1,n-2,1)$ and $S\sim\mathcal R(\alpha,\kappa,\delta)$.
If $\alpha=0$, then the Kravchuk signature of $S$ equals $(2,n-3,1)$ and $S\sim\varphi\bigl(\mathcal R(0,0,1)\bigr)$.
\end{proposition}

\begin{proof}
The Kravchuk signature and the isomorphism class do not change under conjugation, so we may assume that $S$ is reduced to the form \eqref{eq:singleton_first_superdiag}--\eqref{eq:singleton_second_zero}.
First we compute the common kernel of the matrices in $S$.
Let $e_1,\ldots,e_n$ be the standard basis of $\F^n$, let
\[
    h=\sum_{j=1}^n h_je_j\in
    \bigcap_{X\in S}\ker X
\]
be a nonzero vector, and let $r$ be the largest index for which $h_r\ne0$.
If $r\geq5$ (respectively, $r\in\{2,3\}$), then the choice of a matrix $X\in S$ with $v(X)\ne0$ (respectively, $u(X)\ne0$) gives a nonzero coefficient of $e_{r-1}$ in $Xh$, which is impossible.
Let $r=4$.
Considering the coefficient of $e_2$ in $Xh$ and taking into account that $x_{2,4}=0$, we first obtain $h_3=0$.
By formula \eqref{eq:singleton_internal_abc_independent}, for $i=3$ we have $x_{1,4}=\chi_1(X)=-\zeta u(X)+\rho v(X)$, $\rho\ne0$.
We choose $Y\in S$ so that $u(Y)=0$ and $v(Y)\ne0$.
Then $y_{1,4}=\rho v(Y)\ne0$, and the coefficient of $e_1$ in $Yh$ equals $h_4y_{1,4}\ne0$, which is impossible.
Consequently, $r=1$ and
\begin{equation}
\label{eq:singleton_i3_independent_kernel}
    \bigcap_{X\in S}\ker X=\langle e_1\rangle_\F.
\end{equation}

Let $(\nu,\,n-\nu-\mu,\,\mu)$ be the Kravchuk signature of the subalgebra $S$.
From \eqref{eq:singleton_i3_independent_kernel} we have $\mu=1$.
By item~1 of Theorem~\ref{thm:kravchuk} we obtain $\dim_\F\operatorname{Ann}S=\nu\mu=\nu$.
By Lemma~\ref{lem:singleton_c_invariants} the annihilator of the algebra $\mathcal C(\alpha,\kappa,\delta)$ is one-dimensional for $\alpha\ne0$ and two-dimensional for $\alpha=0$.
Therefore, the signature equals $(1,n-2,1)$ for $\alpha\ne0$ and $(2,n-3,1)$ for $\alpha=0$.

We prove that $\delta\ne0$.
Put $L=S/S^2$ and $M=S^2/S^3$.
In view of the isomorphism $S\simeq\mathcal C(\alpha,\kappa,\delta)$ we have $\dim_\F L=\dim_\F M=2$.
The functionals $u,v$ vanish on $S^2$ and therefore define a basis of the dual space $L^*$.
On $M$ we consider the functionals $\ell_1(W)=w_{1,3}$ and $\ell_2(W)=w_{4,6}$.
They vanish on $S^3$.
For $X,Y\in S$ we have $\ell_1(XY)=u(X)u(Y)$ and $\ell_2(XY)=v(X)v(Y)$.
Choosing $U_0,V_0\in S$ so that $u(U_0)=1$, $v(U_0)=0$, $u(V_0)=0$, $v(V_0)=1$, we find that $\ell_1,\ell_2$ are linearly independent on $M$ and, consequently, form a basis of $M^*$.
Therefore, for $\overline X\in L$ the matrix of the map
\[
    L_{\overline X}:L\longrightarrow M,
    \qquad
    \overline Y\longmapsto\overline{XY},
\]
in the bases dual to $u,v$ and $\ell_1,\ell_2$ has the form
\begin{equation}
\label{eq:singleton_i3_independent_rank_matrix}
    [L_{\overline X}]
    =\begin{pmatrix}
        u(X)&0\\
        0&v(X)
      \end{pmatrix}.
\end{equation}
Consequently, $L$ contains exactly two distinct one-dimensional subspaces on whose nonzero elements the rank of $L_{\overline X}$ equals $1$.
By item~3 of Lemma~\ref{lem:singleton_c_invariants} this implies that $\delta\ne0$.

If $\alpha\ne0$, then the first entry of the signature equals $1$, and $S\sim\mathcal R(\alpha,\kappa,\delta)$ by Corollary~\ref{cons:regular_signature}.
If $\alpha=0$, then by Proposition~\ref{prop:singleton_c_alpha_zero} $S\simeq\mathcal C(0,\kappa,\delta)\simeq\mathcal C(0,0,1)$.
The third entry of the signature of $S$ equals $1$, so $S\sim\varphi\bigl(\mathcal R(0,0,1)\bigr)$ by Corollary~\ref{cons:regular_signature}.
\end{proof}

\begin{lemma}
\label{lem:dependent_delta_zero}
Let $n\geq7$, $3\leq i\leq n-4$, $I(S)=\{i\}$, let the subalgebra $S$ be of dependent type, let the first entry of its Kravchuk signature be equal to $1$, and let $S\simeq\mathcal C(\alpha,\kappa,\delta)$.
For $i=3$ assume in addition that $\alpha=0$.
Then $\delta=0$.
\end{lemma}

\begin{proof}
We may assume that $S$ is reduced to the form \eqref{eq:singleton_first_superdiag}--\eqref{eq:singleton_second_zero}.
We choose a matrix $A\in S$ from item~3 of Proposition~\ref{prop:singleton_internal_uv}.
By Proposition~\ref{prop:singleton_jordan_abstract_table} there exists an isomorphism $S\simeq\mathcal C(\alpha',\kappa',\delta')$ that takes $A$ to $x$.
By Lemma~\ref{lem:singleton_c_invariants} the equality $\delta=0$ is equivalent to the equality $\delta'=0$, and the equality $\alpha=0$ is equivalent to the equality $\alpha'=0$, so, changing the notation, we assume that $(\alpha',\kappa',\delta')=(\alpha,\kappa,\delta)$.

Put $m=n-2$ and $B=\F\mathbf 1\oplus\mathcal C(\alpha,\kappa,\delta)$.
By item~3 of Theorem~\ref{thm:kravchuk} the subalgebra $S$ is conjugate to its regular representation.
By Lemma~\ref{lem:ideal_flags} the subalgebra $S$ is obtained from the regular representation $\Lambda$ of the algebra $\mathcal C(\alpha,\kappa,\delta)$ on $B$ by means of some chain of ideals $0=V_0\subset V_1\subset\cdots\subset V_n=B$, $\dim_\F V_j=j$, and, replacing if necessary the identification of $S$ with $\mathcal C(\alpha,\kappa,\delta)$ by its composition with an automorphism of the algebra $S$, we may assume that the matrix $A$ is the matrix of the operator $\Lambda(x)$ in a basis compatible with this chain.
Then multiplication by $x$ induces nonzero maps $V_{j+1}/V_j\longrightarrow V_j/V_{j-1}$ for all $j\ne i$ and the zero map for $j=i$.

We regard $B$ as a module over $\F[x]$, where $x$ acts by multiplication.
From the table \eqref{eq:singleton_c_table} we have the decomposition
\begin{equation}
\label{eq:singleton_deep_fx_module}
    B=\langle \mathbf 1,x,\ldots,x^{m-1}\rangle_\F
      \oplus\langle y,z\rangle_\F,
\end{equation}
where the first summand is a cyclic module of length $m$ and the second is a cyclic module of length $2$.
Since all the maps preceding the position $i$ are nonzero, the space $V_i$ is a cyclic $\F[x]$-module of dimension $i$.
We choose a generator $w_0$ of it.
In view of \eqref{eq:singleton_deep_fx_module} it has the form $w_0=p(x)+q_0y+q_1z$, where $p(x)\in\langle \mathbf 1,x,\ldots,x^{m-1}\rangle_\F$.
Since $i>2$, we have $p(x)\ne0$ and $p(x)=x^kh(x)$, where $k=m-i$, $h(0)\ne0$, and the conditions on $i$ give $2\leq k\leq m-3$.
In addition, $q_0\ne0$.
Indeed, after the position $i$ all the maps induced by multiplication by $x$ are nonzero, so the quotient $B/V_i$ is a cyclic $\F[x]$-module.
If $q_0=0$, then we would have $V_i\subseteq xB$, and the classes of $\mathbf 1$ and $y$ would be linearly independent in $B/(V_i+xB)=B/xB$, which is impossible for a cyclic $\F[x]$-module $B/V_i$.
Multiplying $w_0$ by a nonzero scalar, we assume that
\begin{equation}
\label{eq:singleton_deep_v}
    w_0=x^kh(x)+y+q_1z.
\end{equation}

For every $j\le i-1$ the induced map $V_{j+1}/V_j\to V_j/V_{j-1}$ is nonzero and hence is an isomorphism of one-dimensional spaces.
Therefore, $xV_{j+1}+V_{j-1}=V_j$ for all $j\le i-1$, and by induction on $j$ we obtain $xV_i=V_{i-1}$.
From \eqref{eq:singleton_deep_v} we obtain $xw_0=x^{k+1}h(x)+z$ and $x^rw_0=x^{k+r}h(x)$, $r\geq2$.
Since $h(0)\ne0$, this gives
\begin{equation}
\label{eq:singleton_deep_vim1}
    V_{i-1}
    =\langle
      x^{k+2},x^{k+3},\ldots,x^{m-1},
      x^{k+1}h(x)+z
      \rangle_\F.
\end{equation}

By Lemma~\ref{lem:ideal_flags} we have $\mathcal C(\alpha,\kappa,\delta)V_i\subseteq V_{i-1}$, so $yw_0\in V_{i-1}$.
From $k\geq2$ and the table \eqref{eq:singleton_c_table} we have
\[
    yw_0
    =y^2+q_1yz
    =\alpha x^{m-2}
      +(\kappa+q_1\alpha)x^{m-1}
      +\delta z.
\]
The first two terms belong to $V_{i-1}$.
Indeed, for $i\geq4$ we have $k+2\leq m-2$, and both terms lie in $\langle x^{k+2},\ldots,x^{m-1}\rangle_\F$, whereas for $i=3$ we have $\alpha=0$ and only the term $\kappa x^{m-1}\in V_{i-1}$ remains.
Therefore, $\delta z\in V_{i-1}$.
If $\delta\ne0$, then $z\in V_{i-1}$, and \eqref{eq:singleton_deep_vim1} would imply that $x^{k+1}h(x)\in V_{i-1}$.
However, the elements of the space \eqref{eq:singleton_deep_vim1} that lie in $\F[x]$ are linear combinations of $x^{k+2},\ldots,x^{m-1}$, whereas the coefficient of $x^{k+1}$ in $x^{k+1}h(x)$ equals $h(0)\ne0$.
This is a contradiction.
Consequently, $\delta=0$.
\end{proof}

\begin{proposition}
\label{prop:singleton_i3_dependent_c}
Let $n\geq7$, $I(S)=\{3\}$, let the subalgebra $S$ be of dependent type, and let $S\simeq\mathcal C(\alpha,\kappa,\delta)$.
Then $\alpha=\delta=0$, the Kravchuk signature of $S$ equals $(1,n-3,2)$, and $S\sim\mathcal R(0,\kappa,0)$.
Conversely, for every $\kappa\in \F$ the algebra $\mathcal C(0,\kappa,0)$ has a maximal strictly upper triangular representation of dependent type with $I(S)=\{3\}$.
\end{proposition}

\begin{proof}
As above, we may assume that $S$ is reduced to the form \eqref{eq:singleton_first_superdiag}--\eqref{eq:singleton_second_zero} and, by item~2 of Proposition~\ref{prop:singleton_internal_uv}, that also $u=v=t$.
For $i=3$ there exists $\xi\in \F$ such that
\[
    x_{1,4}=\chi_1(X)=\xi t(X),
    \qquad \forall X\in S.
\]
In addition, in view of \eqref{eq:singleton_first_superdiag} and \eqref{eq:singleton_second_zero} we have $x_{1,2}=t(X)$, $x_{3,4}=0$, and $x_{2,4}=0$.
Therefore, for every $X\in S$ we have $X(e_4-\xi e_2)=0$ and $Xe_1=0$, where $e_1,\ldots,e_n$ is the standard basis of $\F^n$.
Consequently, the common kernel of $S$ is at least two-dimensional.
On the other hand, by Proposition~\ref{prop:singleton_internal_uv} the subalgebra $S$ contains a matrix of rank $n-2$, whose kernel is two-dimensional and contains the common kernel of $S$.
Hence, the common kernel of $S$ is two-dimensional.

Let $(\nu,\,n-\nu-\mu,\,\mu)$ be the Kravchuk signature of the subalgebra $S$.
Then $\mu=2$, and by item~1 of Theorem~\ref{thm:kravchuk} we obtain $\dim_\F\operatorname{Ann}S=2\nu\geq2$.
By Lemma~\ref{lem:singleton_c_invariants} the annihilator of the algebra $\mathcal C(\alpha,\kappa,\delta)$ is one-dimensional for $\alpha\ne0$ and two-dimensional for $\alpha=0$.
Consequently, $\alpha=0$, $\nu=1$, and the Kravchuk signature of $S$ equals $(1,n-3,2)$.
By Corollary~\ref{cons:regular_signature} we obtain $S\sim\mathcal R(0,\kappa,\delta)$.

Since $\nu=1$ and $\alpha=0$, Lemma~\ref{lem:dependent_delta_zero} gives $\delta=0$, that is, $S\sim\mathcal R(0,\kappa,0)$.
The converse assertion is proved in item~2 of Proposition~\ref{prop:singleton_c_realizations}.
\end{proof}

\begin{remark}
\label{rem:phi_n_minus_3}
Applying Propositions~\ref{prop:singleton_i3_independent_c} and~\ref{prop:singleton_i3_dependent_c} to the subalgebra $\varphi(S)$ and taking into account that $\varphi$ preserves the type and that $\varphi(\mathcal R(\alpha,\kappa,\delta))\sim\mathcal R(\alpha,\kappa,\delta)$ for $\alpha\ne0$, we obtain the corresponding assertions for $I(S)=\{n-3\}$.
Namely, if $S\simeq\mathcal C(\alpha,\kappa,\delta)$ is of independent type, then $\delta\ne0$, where $S\sim\mathcal R(\alpha,\kappa,\delta)$ for $\alpha\ne0$ and $S\sim\mathcal R(0,0,1)$ for $\alpha=0$.
If $S$ is of dependent type, then $\alpha=\delta=0$, the Kravchuk signature of $S$ equals $(2,n-3,1)$, and $S\sim\varphi(\mathcal R(0,\kappa,0))$.
\end{remark}

\begin{proposition}
\label{prop:singleton_deep_interior_delta_zero}
Let $n\geq8$, $4\leq i\leq n-4$, $I(S)=\{i\}$, and $S\simeq\mathcal C(\alpha,\kappa,\delta)$.
Then $S$ is of dependent type and $\delta=0$.
Moreover, $S\sim\mathcal R(\alpha,\kappa,0)$ if $\alpha\ne0$, and for $\alpha=0$ the subalgebra $S$ is conjugate to $\mathcal R(0,\kappa,0)$ or $\varphi(\mathcal R(0,\kappa,0))$.
Conversely, for all $\alpha,\kappa\in \F$ the algebra $\mathcal C(\alpha,\kappa,0)$ has a maximal strictly upper triangular representation with $I(S)=\{i\}$ for every $i$ in the indicated range.
\end{proposition}

\begin{proof}
By Proposition~\ref{prop:singleton_internal_uv} the subalgebra $S$ is of dependent type.
Let $(\nu,\,n-\nu-\mu,\,\mu)$ be the Kravchuk signature of the subalgebra $S$.
By item~1 of Theorem~\ref{thm:kravchuk} and Lemma~\ref{lem:singleton_c_invariants} we have $\nu\mu=1$ for $\alpha\ne0$ and $\nu\mu=2$ for $\alpha=0$.
Consequently, for $\alpha\ne0$ the signature equals $(1,n-2,1)$, and for $\alpha=0$ it equals $(1,n-3,2)$ or $(2,n-3,1)$.
In the last case we replace $S$ by $\varphi(S)$.
Then $I(\varphi(S))=\{n-i\}$, the condition $4\leq n-i\leq n-4$ is preserved, $\varphi(S)\simeq S$, the type does not change, and the first entry of the signature becomes equal to $1$.
Now $\delta=0$ by Lemma~\ref{lem:dependent_delta_zero}.

We return to the original subalgebra $S\simeq\mathcal C(\alpha,\kappa,0)$.
If the first entry of its signature equals $1$, then $S\sim\mathcal R(\alpha,\kappa,0)$, and if the third entry equals $1$, then $S\sim\varphi(\mathcal R(\alpha,\kappa,0))$ (Corollary~\ref{cons:regular_signature}).
For $\alpha\ne0$ both conditions are satisfied and $\varphi(\mathcal R(\alpha,\kappa,0))\sim\mathcal R(\alpha,\kappa,0)$.

The converse assertion is proved in item~2 of Proposition~\ref{prop:singleton_c_realizations}.
\end{proof}

\section{The boundary singleton case for \texorpdfstring{$n\geq6$}{n >= 6}}
\label{sec:edge}
We consider the remaining case $i = 2$.
The case $I(S)=\{n-2\}$ is obtained from it by applying the antiautomorphism $\varphi$.
We shall prove that for $I(S)=\{2\}$ the subalgebra $S$ is conjugate to $\mathcal R(0,0,0)$ or $\mathcal R(0,0,1)$ (Proposition~\ref{prop:singleton_i2_classification}).
In this section we also consider the case $n=6$, that is, $m=4$.
For $\alpha=\kappa=0$ the definition of the algebras $\mathcal C(0,0,\delta)$, $\mathcal R(0,0,\delta)$ and the assertions of Lemmas~\ref{lem:singleton_c_presentation} and~\ref{lem:singleton_c_invariants}, Proposition~\ref{prop:singleton_regular_representation}, Corollary~\ref{cons:regular_signature}, and item~1 of Proposition~\ref{prop:singleton_c_alpha_zero} remain valid for $m=4$, which is verified by repeating their proofs verbatim.

\begin{proposition}
\label{prop:singleton_i2_classification}
Let $n\geq6$ and $I(S)=\{2\}$.
Then $S$ is conjugate to exactly one of the two nonconjugate subalgebras $\mathcal R(0,0,0)$, $\mathcal R(0,0,1)$.
In the first case $S$ is of dependent type, and in the second case it is of independent type.
Both subalgebras have dimension $n-1$ and Kravchuk signature $(1,n-3,2)$.
Conversely, each of them admits a strictly upper triangular realization with $I(S)=\{2\}$ of the indicated type.
\end{proposition}

\begin{proof}
After the conjugation indicated in Lemma~\ref{lem:singleton_normalization} we may assume that for every $X\in S$
\begin{equation}
\label{eq:singleton_i2_first_second_normal}
\begin{gathered}
    x_{1,2}=u(X),
    \qquad x_{2,3}=0,\\
    x_{j,j+1}=v(X),\qquad 3\leq j\leq n-1,\\
    x_{1,3}=x_{2,4}=0,
\end{gathered}
\end{equation}
where $u=f_1$ and $v=f_{n-1}$ are nonzero linear functionals on $S$.
Put
\[
    \chi_2(X)=x_{1,4},
    \qquad
    \chi_3(X)=x_{2,5}.
\]
For $X_1,\ldots,X_{n-3}\in S$, expanding the product by definition gives
\[
    (X_1\cdots X_{n-3})_{3,n}
    =\prod_{k=1}^{n-3}v(X_k).
\]
At the position $(1,n)$ only two terms can remain, corresponding to the omissions $\{2,3\}$ and $\{3,4\}$, so that
\[
\begin{aligned}
    (X_1\cdots X_{n-3})_{1,n}
    ={}&\chi_2(X_1)\prod_{k=2}^{n-3}v(X_k)
      +u(X_1)\chi_3(X_2)\prod_{k=3}^{n-3}v(X_k).
\end{aligned}
\]
The symmetry of the product in its arguments first gives $\chi_3=\lambda_0 v$ for some $\lambda_0\in \F$ (interchanging $X_2$ and $X_3$) and then $\chi_2=-\lambda_0 u+\mu_0 v$ for some $\mu_0\in \F$ (interchanging $X_1$ and $X_2$).

Conjugation by the matrix $G_1=E-\mu_0 E_{1,3}$ replaces $\chi_2$ by $-\lambda_0 u$ and does not change the equalities \eqref{eq:singleton_i2_first_second_normal} or the functional $\chi_3$.
After that, conjugation by the matrix $G_2=E-\lambda_0 E_{2,4}$ simultaneously annihilates the entries at the positions $(1,4)$ and $(2,5)$ and preserves \eqref{eq:singleton_i2_first_second_normal}.
Thus, after conjugation by the matrix $G_2G_1$ we may assume that
\[
    x_{1,4}=x_{2,5}=0,
    \qquad \forall X\in S.
\]

We choose $A\in S$ so that $u(A)\ne0$ and $v(A)\ne0$.
Such an element exists because the union of the kernels of two nonzero linear functionals does not coincide with the whole space $S$.
The equality $(A^{n-3})_{3,n}=v(A)^{n-3}\ne0$ implies that the nilpotency index of $A$ equals $n-2$.
The minor formed by the rows $1,3,4,\ldots,n-1$ and the columns $2,4,5,\ldots,n$ is upper triangular with nonzero diagonal $u(A),v(A),\ldots,v(A)$.
Consequently, $\operatorname{rank}A\geq n-2$, and since $A^{n-2}=0$, we have $\operatorname{rank}A=n-2$.

Let $e_1,\ldots,e_n$ be the standard basis of $\F^n$.
The subspace $V_2=\langle e_1,e_2\rangle_\F$ is invariant under $S$, and the restriction $A|_{V_2}$ is a single Jordan block of size $2$.
On the quotient space $\F^n/V_2$ the operator induced by $A$ has a single Jordan block of size $m=n-2$.
We construct an $A$-invariant complement $W$ to $V_2$.
Let the image of $w\in \F^n$ in $\F^n/V_2$ be a cyclic vector, and put $W=\langle w,Aw,\ldots,A^{m-1}w\rangle_\F$.
The images of the vectors $w,Aw,\ldots,A^{m-1}w$ form a basis of $\F^n/V_2$.
Therefore, these vectors are linearly independent, and their linear span intersects $V_2$ only in zero.
The equality $A^m=0$ ensures that this span is $A$-invariant.
In the corresponding basis $A=J_2\oplus J_m$, where $J_r=\sum_{j=1}^{r-1}E_{j,j+1}$, and every matrix $X\in S$ commutes with $A$, preserves $V_2$, and is nilpotent.
By the theorem on the structure of the centralizer of a Jordan matrix (see \cite[Chap.~1, Theorem~6]{Suprunenko2003}), the diagonal blocks of $X$ are polynomials in $J_2$ and $J_m$, respectively, without constant terms because $X$ is nilpotent, and the upper right block $X_{1,2}$ of size $2\times m$ satisfies the equality $J_2X_{1,2}=X_{1,2}J_m$, whose solutions form a two-dimensional space with basis
\[
    C_0=E^{(2,m)}_{1,m-1}+E^{(2,m)}_{2,m},
    \qquad
    C_1=E^{(2,m)}_{1,m},
\]
where $E^{(2,m)}_{p,q}$ is the $2\times m$ matrix with a single entry $1$ at the position $(p,q)$ and zeros elsewhere.
Therefore, $X$ has the block form
\begin{equation}
\label{eq:singleton_i2_block_x}
    X=
    \begin{pmatrix}
        d(X)J_2 & c(X)C_0+c_1(X)C_1\\
        0 & \displaystyle\sum_{r=1}^{m-1}a_r(X)J_m^r
    \end{pmatrix},
\end{equation}
where $d,c,c_1,a_1,\ldots,a_{m-1}$ are linear functionals on $S$.
Under the identification of this block representation with the original strictly upper triangular one we have
\[
    d(X)=\frac{u(X)}{u(A)},
    \qquad
    a_1(X)=\frac{v(X)}{v(A)}.
\]
The first equality follows from the action on $V_2$, and the second follows from comparing the first superdiagonals of the operators induced on $\F^n/V_2$, where $X$ is a polynomial in $A$.
It follows from $J_2C_0=C_0J_m=C_1$ and $J_2C_1=C_1J_m=0$ that the commutativity condition for two elements $X,Y\in S$ is equivalent to
\begin{equation}
\label{eq:singleton_i2_comm}
    \bigl(d(X)-a_1(X)\bigr)c(Y)
    -\bigl(d(Y)-a_1(Y)\bigr)c(X)=0.
\end{equation}

We show that $c\ne0$.
If $c=0$ on $S$, then all matrices of the form \eqref{eq:singleton_i2_block_x} with $c=0$ form a commutative nilpotent subalgebra containing $S$.
Maximality would force $S$ to coincide with this subalgebra.
But then the matrix
\[
    R=
    \begin{pmatrix}
        0&0\\
        B_1&0
    \end{pmatrix},
    \qquad
    B_1=E^{(m,2)}_{1,2},
\]
would commute with all elements of $S$ and would satisfy the equalities $R^2=0$, $RS=SR=(0)$, whereas $R\notin S$.
Then $S+\langle R\rangle_\F$ would be a larger commutative nilpotent subalgebra.
This is a contradiction.
Consequently, $c\ne0$.

It follows from \eqref{eq:singleton_i2_comm} that $d-a_1=\lambda c$ for some $\lambda\in \F$.
The set of all matrices of the form \eqref{eq:singleton_i2_block_x} satisfying $d-a_1=\lambda c$ is a commutative nilpotent subalgebra.
By maximality, $S$ coincides with it.
In this subalgebra the parameters $a_1,c$ are independent, so the functionals $d,a_1$ are linearly dependent if and only if $\lambda=0$.
In view of the equalities obtained for $d,a_1$, the same is true for the original functionals $u,v$.
Consequently, the original representation of $S$ is of dependent type for $\lambda=0$ and of independent type for $\lambda\ne0$.
Returning to the standard numbering of the basis vectors, we obtain
\[
    S\sim
    \mathcal B_\lambda
    =\langle \widetilde U,\widetilde U^2,\ldots,\widetilde U^{n-3},T_\lambda,E_{1,n}\rangle_\F,
\]
where
\[
\begin{aligned}
    \widetilde U&=E_{1,2}+E_{3,4}+E_{4,5}+\cdots+E_{n-1,n},\\
    T_\lambda&=\lambda E_{1,2}+E_{1,n-1}+E_{2,n}.
\end{aligned}
\]
We have
\[
    \widetilde UT_\lambda=E_{1,n},
    \qquad
    T_\lambda^2=\lambda E_{1,n},
    \qquad
    \widetilde U^2T_\lambda=\widetilde UE_{1,n}=T_\lambda E_{1,n}=E_{1,n}^2=0.
\]
Thus, the map $x\mapsto\widetilde U$, $y\mapsto T_\lambda$, $z\mapsto E_{1,n}$ defines an isomorphism $\mathcal C(0,0,\lambda)\simeq\mathcal B_\lambda$.
In particular, $\dim_\F S=n-1$.

The vectors
\[
    e_n,\ \widetilde Ue_n,\ldots,\widetilde U^{n-3}e_n,\
    T_\lambda e_n,\ \widetilde UT_\lambda e_n
\]
coincide with $e_n,e_{n-1},\ldots,e_3,e_2,e_1$, respectively, and form a basis of $\F^n$.
Thus, $e_n$ is a cyclic vector, and the map $\F E\oplus\mathcal B_\lambda\to\F^n$, $X\mapsto Xe_n$, is an isomorphism of modules.
Therefore, for every $\lambda\in\F$ the subalgebra $\mathcal B_\lambda$ is conjugate to the regular representation $\mathcal R(0,0,\lambda)$, is maximal, and has signature $(1,n-3,2)$ by Corollary~\ref{cons:regular_signature}.
If $\lambda\ne0$, then $\mathcal C(0,0,\lambda)\simeq\mathcal C(0,0,1)$ by item~1 of Proposition~\ref{prop:singleton_c_alpha_zero}, and hence $\mathcal R(0,0,\lambda)\sim\mathcal R(0,0,1)$.
Finally, $\mathcal C(0,0,0)\not\simeq\mathcal C(0,0,1)$ by Lemma~\ref{lem:singleton_c_invariants}, so the subalgebras $\mathcal R(0,0,0)$ and $\mathcal R(0,0,1)$ are not conjugate.

The converse assertion follows from the same construction.
For a general element
\[
\begin{gathered}
    X=a\widetilde U+bT_\lambda+X',\\
    X'\in\langle\widetilde U^2,\ldots,\widetilde U^{n-3},E_{1,n}\rangle_\F
\end{gathered}
\]
the first superdiagonal of $\mathcal B_\lambda$ equals $(a+\lambda b,\ 0,\ a,\ldots,a)$.
Consequently, $I(\mathcal B_\lambda)=\{2\}$, and the realization is of dependent type for $\lambda=0$ and of independent type for $\lambda\ne0$.
Choosing $\lambda=0$ and $\lambda=1$, we obtain the required realizations.
\end{proof}

\begin{remark}
\label{rem:phi_n_minus_2}
Applying $\varphi$, we find that for $I(S)=\{n-2\}$ the subalgebra $S$ is conjugate to exactly one of the subalgebras
\[
    \varphi\bigl(\mathcal R(0,0,0)\bigr),
    \qquad
    \varphi\bigl(\mathcal R(0,0,1)\bigr),
\]
which have signature $(2,n-3,1)$.
In the first case $S$ is of dependent type, and in the second case it is of independent type.
Both singleton realizations exist because $\varphi$ preserves the type.
\end{remark}

\section{Classification up to conjugacy for \texorpdfstring{$n\geq7$}{n >= 7}}
\label{sec:summary}
We collect the results obtained above in a single statement.
Recall that the subalgebra $\mathcal R(\alpha,\kappa,\delta)\subseteq N_n(\F)$ is generated by the matrices $U$, $V$ from \eqref{eq:singleton_regular_u}, \eqref{eq:singleton_regular_v}, and $\varphi(\mathcal R(\alpha,\kappa,\delta))$ is obtained from it by reflecting all matrices in the antidiagonal.

\begin{theorem}
\label{thm:singleton_n_ge7_classification}
Let $\F$ be an arbitrary field, let $n\geq7$, and let $S\subseteq M_n(\F)$ be a maximal commutative nilpotent subalgebra of nilpotency index $n-2$ that is conjugate to some subalgebra $S'\subseteq N_n(\F)$ with a singleton set $I(S')=\{i\}$.
Then $\dim_\F S=n-1$, and the subalgebra $S$ is isomorphic to one of the algebras $\mathcal C(\alpha,\kappa,\delta)$ and is conjugate to one of the subalgebras of the following four families.

\begin{enumerate}
\item[\textup{A.}] \textup{The case $\alpha\delta\ne0$.} The subalgebras $\mathcal R(\tau,0,1)$, $\tau\in \F^*$.
Their Kravchuk signature equals $(1,n-2,1)$.
For $\tau_1,\tau_2\in \F^*$ we have
\[
    \mathcal R(\tau_1,0,1)\sim \mathcal R(\tau_2,0,1)
    \quad\Longleftrightarrow\quad
    \frac{\tau_1}{\tau_2}
    \in(\F^*)^{\gcd(3,n)}.
\]

\item[\textup{B.}] \textup{The case $\alpha\ne0$, $\delta=0$. This family arises only for $n\geq8$.} The subalgebras $\mathcal R(\alpha,\kappa,0)$, $\alpha\in \F^*$, $\kappa\in \F$.
Their Kravchuk signature equals $(1,n-2,1)$.
If $\operatorname{char}\F\ne2$ or $n$ is odd, then $\mathcal R(\alpha,\kappa,0)\sim\mathcal R(\alpha,0,0)$ and
\[
    \mathcal R(\alpha_1,0,0)\sim
    \mathcal R(\alpha_2,0,0)
    \quad\Longleftrightarrow\quad
    \frac{\alpha_1}{\alpha_2}
    \in(\F^*)^{\gcd(2,n-4)}.
\]
If $\operatorname{char}\F=2$ and $n$ is even, then
\[
\begin{aligned}
    &\mathcal R(\alpha_1,\kappa_1,0)\sim
    \mathcal R(\alpha_2,\kappa_2,0)\\
    &\quad\Longleftrightarrow\quad
    \frac{\alpha_1}{\alpha_2}\in(\F^*)^2
    \quad\text{and}\quad
    (\kappa_1=0\Longleftrightarrow\kappa_2=0).
\end{aligned}
\]
In particular, in this case every subalgebra of family~B is conjugate to $\mathcal R(\alpha,0,0)$ or $\mathcal R(\alpha,\alpha,0)$ for some $\alpha\in\F^*$.

\item[\textup{C.}] \textup{The case $\alpha=\delta=0$.} The subalgebras $\mathcal R(0,\kappa,0)$ and $\varphi\bigl(\mathcal R(0,\kappa,0)\bigr)$, $\kappa\in \F$.
The former have signature $(1,n-3,2)$, and the latter have signature $(2,n-3,1)$.
The subalgebra $\mathcal R(0,0,0)$ is not conjugate to any of the subalgebras $\mathcal R(0,\kappa,0)$, $\kappa\ne0$, and for $\kappa_1,\kappa_2\in \F^*$
\[
    \mathcal R(0,\kappa_1,0)\sim
    \mathcal R(0,\kappa_2,0)
    \quad\Longleftrightarrow\quad
    \frac{\kappa_1}{\kappa_2}
    \in(\F^*)^{\gcd(2,n-3)}.
\]
The same criteria hold for the subalgebras $\varphi\bigl(\mathcal R(0,\kappa,0)\bigr)$.

\item[\textup{D.}] \textup{The case $\alpha=0$, $\delta\ne0$.} The two subalgebras $\mathcal R(0,0,1)$ and $\varphi\bigl(\mathcal R(0,0,1)\bigr)$.
Their signatures equal $(1,n-3,2)$ and $(2,n-3,1)$, respectively.
\end{enumerate}

Subalgebras of different families \textup{A--D} are pairwise nonconjugate, and subalgebras of the form $\mathcal R(0,\kappa,\delta)$ are not conjugate to subalgebras of the form $\varphi(\mathcal R(0,\kappa',\delta'))$.

The values of $i$ for which the listed subalgebras are conjugate to a subalgebra $S'\subseteq N_n(\F)$ with $I(S')=\{i\}$ and the type of such a subalgebra $S'$ in the sense of Definition~\textup{\ref{defn:type}} are given in Table~\textup{\ref{tab:n_ge7}}.
\end{theorem}

\begin{table}[htbp]
\centering
\caption{Singleton strictly upper triangular realizations of the subalgebras in Theorem~\ref{thm:singleton_n_ge7_classification}. The range $4\leq i\leq n-4$ is nonempty only for $n\geq8$.}
\label{tab:n_ge7}
\renewcommand{\arraystretch}{1.15}
\begin{tabularx}{\linewidth}{@{}l>{\raggedright\arraybackslash}p{0.2\linewidth}>{\raggedright\arraybackslash}Xl@{}}
\toprule
Family & Subalgebra & Values of $i$ & Type of realization\\
\midrule
A & $\mathcal R(\tau,0,1)$, $\tau\ne0$ & $i=3$ or $i=n-3$ & independent\\
B & $\mathcal R(\alpha,\kappa,0)$, $\alpha\ne0$ & $4\leq i\leq n-4$ & dependent\\
C & $\mathcal R(0,\kappa,0)$ & $i=3$ or $4\leq i\leq n-4$, and also $i=2$ for $\kappa=0$ & dependent\\
C & $\varphi(\mathcal R(0,\kappa,0))$ & $i=n-3$ or $4\leq i\leq n-4$, and also $i=n-2$ for $\kappa=0$ & dependent\\
D & $\mathcal R(0,0,1)$ & $i=2$ or $i=n-3$ & independent\\
D & $\varphi(\mathcal R(0,0,1))$ & $i=n-2$ or $i=3$ & independent\\
\bottomrule
\end{tabularx}
\end{table}

\begin{proof}
Replacing $S$ by a conjugate subalgebra, we assume that $S\subseteq N_n(\F)$ and $I(S)=\{i\}$.
By Lemma~\ref{lem:singleton_normalization} we have $2\leq i\leq n-2$.

If $i=2$, then by Proposition~\ref{prop:singleton_i2_classification} the subalgebra $S$ is conjugate to $\mathcal R(0,0,0)$ in the case of dependent type and to $\mathcal R(0,0,1)$ in the case of independent type.
If $i=n-2$, then $S$ is conjugate to $\varphi(\mathcal R(0,0,0))$ in the case of dependent type and to $\varphi(\mathcal R(0,0,1))$ in the case of independent type (Remark~\ref{rem:phi_n_minus_2}).
Let $3\leq i\leq n-3$.
By Theorem~\ref{thm:POMI2026_main} we have $\dim_\F S=n-1$ and $S\simeq\mathcal C(\alpha,\kappa,\delta)$ for some $\alpha,\kappa,\delta\in\F$.
For $i=3$ it follows from Propositions~\ref{prop:singleton_i3_independent_c} and~\ref{prop:singleton_i3_dependent_c} that $S$ is conjugate to $\mathcal R(\alpha,\kappa,\delta)$ with $\alpha\delta\ne0$ or to $\varphi(\mathcal R(0,0,1))$ in the case of independent type and to $\mathcal R(0,\kappa,0)$ in the case of dependent type.
For $i=n-3$ we similarly obtain $\mathcal R(\alpha,\kappa,\delta)$ with $\alpha\delta\ne0$ or $\mathcal R(0,0,1)$ in the case of independent type and $\varphi(\mathcal R(0,\kappa,0))$ in the case of dependent type (Remark~\ref{rem:phi_n_minus_3}).
Finally, for $4\leq i\leq n-4$ by Proposition~\ref{prop:singleton_deep_interior_delta_zero} the subalgebra $S$ is of dependent type and is conjugate to $\mathcal R(\alpha,\kappa,0)$ with $\alpha\ne0$, to $\mathcal R(0,\kappa,0)$, or to $\varphi(\mathcal R(0,\kappa,0))$.
If $\alpha\delta\ne0$, then by item~2 of Proposition~\ref{prop:singleton_c_alpha_nonzero} we have $\mathcal C(\alpha,\kappa,\delta)\simeq\mathcal C(\tau,0,1)$ for $\tau=\alpha/\delta^2$, and hence $\mathcal R(\alpha,\kappa,\delta)\sim\mathcal R(\tau,0,1)$.
This proves that the list is complete and that each value of $i$ and each combination of this value with a type can occur only for the subalgebras indicated in Table~\ref{tab:n_ge7}.

The existence of the singleton realizations listed in Table~\ref{tab:n_ge7} is established in Propositions~\ref{prop:singleton_c_realizations}, \ref{prop:singleton_i3_dependent_c}, and~\ref{prop:singleton_i2_classification} together with an application of the antiautomorphism $\varphi$.
For family~A with $i=n-3$ we also use the conjugacy $\varphi(\mathcal R(\tau,0,1))\sim\mathcal R(\tau,0,1)$ from Corollary~\ref{cons:regular_signature}.

The signatures were computed in Corollary~\ref{cons:regular_signature}.
The first entry of the signature of each of the subalgebras $\mathcal R(\alpha,\kappa,\delta)$ equals $1$, so by item~3 of Theorem~\ref{thm:kravchuk} two such subalgebras are conjugate if and only if the corresponding algebras $\mathcal C(\alpha,\kappa,\delta)$ are isomorphic.
Consequently, the conjugacy criteria within families A and B follow from Proposition~\ref{prop:singleton_c_alpha_nonzero}, and those within family C follow from Proposition~\ref{prop:singleton_c_alpha_zero}.
For subalgebras of the form $\varphi(\mathcal R(0,\kappa,0))$ it suffices to apply $\varphi$.
The existence of the representatives $\mathcal R(\alpha,0,0)$, $\mathcal R(\alpha,\alpha,0)$ in family~B for $\operatorname{char}\F=2$ and even $n$ also follows from the indicated criterion.

Different Kravchuk signatures separate the classes with signatures $(1,n-2,1)$, $(1,n-3,2)$, and $(2,n-3,1)$.
Within the signature $(1,n-2,1)$ the algebras of families A and B are not isomorphic by Lemma~\ref{lem:singleton_c_invariants} because $\delta\ne0$ for the former and $\delta=0$ for the latter.
The same invariant separates families C and D within each of the two remaining signatures.
\end{proof}

In the notation of \cite[Chap.~3, \S~2]{Suprunenko2003} the algebra $\mathcal C(1,0,\delta)$ coincides with $N_\delta$, and $\mathcal C(0,\beta,\delta)$ coincides with $N_{\beta,\delta}$.
Over an algebraically closed field all quotient groups $\F^*/(\F^*)^k$ are trivial, and for $n\geq8$ the singleton case gives eight conjugacy classes, which for $\F=\mathbb C$ coincide with the classes $N_2$--$N_9$ in \cite[Chap.~3, \S~2, Theorem~2]{Suprunenko2003}, whereas for $\operatorname{char}\F=2$ and even $n$ it gives nine classes because family~B contains the two classes $\mathcal R(1,0,0)$ and $\mathcal R(1,1,0)$.

\begin{proposition}
\label{prop:singleton_brown}
Let $n\geq7$, $m=n-2$, $J=\mathcal C(\alpha,\kappa,\delta)$, and $R=\F\mathbf 1\oplus J$.
In the terminology of Brown \cite[Definitions~2.1 and~2.6]{Brown1997}, the algebra $R$ is not a $C_1$-construction, and it is a $C_2$-construction if and only if $\delta\ne0$, that is, for families~\textup{A} and~\textup{D} of Theorem~\textup{\ref{thm:singleton_n_ge7_classification}}.
\end{proposition}

\begin{proof}
In the case of $C_1$ we have $R\simeq B\ltimes N$, where $B$ is a local algebra with radical $\mathfrak m_B$ and $N$ is a finite-dimensional $B$-module with zero annihilator.
If $t$ is the nilpotency index of $\mathfrak m_B$, then $\mathfrak m_B^{t-1}N\ne0$, and the $j$th power of the radical of the idealization equals $\mathfrak m_B^j\oplus\mathfrak m_B^{j-1}N$ for $j\geq1$.
Consequently, $m=t+1$, and the filtrations of the algebra $B$ and the module $N$ by the powers of $\mathfrak m_B$ give $\dim_\F B,\dim_\F N\geq t$.
Then $n=\dim_\F R=\dim_\F B+\dim_\F N\geq2(m-1)=2(n-3)>n$, a contradiction.

In the case of $C_2$ we have $R\simeq B[X]/(\mathfrak m_B X,X^p-w)$, where $p\geq2$ and $w$ is a nonzero element of the socle of $B$.
The image of $X$ in $J/J^2$ is nonzero and is completed to a basis by the image of some $b\in\mathfrak m_B$.
Since $bX=0$, the multiplication operators from $J/J^2$ to $J^2/J^3$ corresponding to these two directions have nontrivial kernels.
By Lemma~\ref{lem:singleton_c_invariants} both operators have rank~$1$, and two distinct directions of this kind exist only for $\delta\ne0$.

Conversely, for $\delta\ne0$, by Propositions~\ref{prop:singleton_c_alpha_zero} and~\ref{prop:singleton_c_alpha_nonzero} we may assume that $\delta=1$ and $\kappa=0$.
Put $u=x-y$, $v=y+\alpha x^{m-3}$, and $w=x^{m-1}$.
From \eqref{eq:singleton_c_table} we obtain $uv=0$, $u^{m-1}=w$, $v^3=\alpha w$, and $v^2\equiv xy\pmod{J^3}$.
Therefore, $B=\F[v,w]\subset R$ has the basis $\mathbf 1,v,v^2,w$, and $\mathfrak m_B u=0$.
The images of $u,v$ form a basis of $J/J^2$, whence $R=B[u]$.
The homomorphism $B[X]/(\mathfrak m_B X,X^{m-1}-w)\to R$ that takes $X$ to $u$ is surjective, and both algebras have dimension $m+2$.
This gives the required representation.
\end{proof}

\section{The case \texorpdfstring{$n=6$}{n = 6}}
\label{sec:n6}
For $n=6$ the nilpotency index of the subalgebra $S$ equals $4$, and by Lemma~\ref{lem:singleton_normalization} the equality $I(S)=\{i\}$ is possible only for $i\in\{2,3,4\}$.
The values $i=2$ and $i=4$ were considered in Proposition~\ref{prop:singleton_i2_classification} and Remark~\ref{rem:phi_n_minus_2}.
For the remaining value $i=3$ Propositions~\ref{prop:singleton_internal_uv} and~\ref{prop:singleton_jordan_abstract_table} do not apply, and this case requires separate consideration.
In contrast to the case $i=3$ for $n\geq7$, the answer here depends on whether the characteristic of the field equals $2$ or $3$.

We begin with an auxiliary statement that allows us to recognize regular representations.
We denote by $e_1,\ldots,e_n$ the standard basis of the space $\F^n$.

\begin{lemma}
\label{lem:cyclic_vector}
Let $\mathcal N\subseteq N_n(\F)$ be a commutative subalgebra of dimension $n-1$, and suppose that there exist matrices $X_1,\ldots,X_n\in\F E\oplus\mathcal N$ such that the vectors $X_1e_n,\ldots, X_ne_n$ span the space $\F^n$.
Then the following assertions hold.
\begin{enumerate}
    \item The subalgebra $\mathcal N$ coincides with its regular representation of degree $n$ written in a suitable basis and is a maximal commutative nilpotent subalgebra of $M_n(\F)$.
    \item If the nilpotency index of $\mathcal N$ is greater than $2$, then the first entry of its Kravchuk signature equals $1$.
    \item Two subalgebras satisfying the conditions of the lemma are conjugate if and only if they are isomorphic.
\end{enumerate}
\end{lemma}

\begin{proof}
Put $B=\F E\oplus\mathcal N$ and consider the linear map $\varepsilon:B\to\F^n$, $\varepsilon(X)=Xe_n$.
By assumption it is surjective, and since $\dim_\F B=n$, it is bijective.
In addition, $\varepsilon(XY)=X\varepsilon(Y)$ for all $X,Y\in B$.
Therefore, in the basis $\varepsilon^{-1}(e_1),\ldots,\varepsilon^{-1}(e_n)$ of the algebra $B$ the operator of multiplication by an element $X\in\mathcal N$ has the matrix $X$, that is, $\mathcal N$ coincides with its regular representation written in this basis.
Maximality is proved in the same way as in Proposition~\ref{prop:singleton_regular_representation} because the corresponding argument uses only the commutativity of the algebra $B$ and the presence of an identity in it.
Further, the subspace $\sum_{X\in\mathcal N}\operatorname{im}X=\varepsilon(\mathcal NB)=\varepsilon(\mathcal N)$ has dimension $n-1$, which proves the second assertion.
The third assertion follows from the first because isomorphic algebras have conjugate regular representations.
\end{proof}

We introduce subalgebras that will serve as representatives of the conjugacy classes for $i=3$.

\begin{notation}
\label{notn:n6_algebras}
For $\omega,\theta\in\F$ put
\[
\begin{gathered}
    P=E_{1,2}+E_{2,3}+E_{3,6},
    \qquad
    Q_\omega=\omega E_{1,4}+E_{4,5}+E_{5,6},\\
    U_\theta=E_{1,2}+E_{2,3}+\theta E_{1,4}+E_{4,5}+E_{5,6},\\
    D=E_{1,4}+E_{2,5}+E_{3,6},
    \qquad
    R=E_{1,3}+D,
\end{gathered}
\]
and denote
\begin{equation}
\label{eq:n6_algebras}
\begin{aligned}
    \mathcal S(\omega)&=\langle P,P^2,Q_\omega,Q_\omega^2,E_{1,6}\rangle_\F,\\
    \mathcal T_\theta&=\langle U_\theta,U_\theta^2,D,U_\theta D,E_{1,6}\rangle_\F,\\
    \mathcal A_\theta&=\langle U_\theta,U_\theta^2,R,U_\theta R,E_{1,6}\rangle_\F.
\end{aligned}
\end{equation}
\end{notation}

For a commutative nilpotent algebra $\mathcal N$ we put, as in Lemma~\ref{lem:singleton_c_invariants}, $L=\mathcal N/\mathcal N^2$ and $M=\mathcal N^2/\mathcal N^3$, and for $\overline w\in L$ we consider the linear map $L_{\overline w}:L\to M$, $\overline v\mapsto\overline{wv}$.
We call a one-dimensional subspace $L_0\subseteq L$ \emph{special} if $\operatorname{rank}L_{\overline w}=1$ for all nonzero $\overline w\in L_0$.
An isomorphism of algebras takes special subspaces to special subspaces.

\begin{lemma}
\label{lem:n6_representatives}
Let $\omega,\theta\in\F$, and let $\mathcal N$ be one of the subalgebras $\mathcal S(\omega)$, $\mathcal T_\theta$, $\mathcal A_\theta$.
Then the following assertions hold.
\begin{enumerate}
    \item $\mathcal N$ is a commutative subalgebra of $N_6(\F)$ of dimension $5$, the product of any four of its elements is zero, and we have the equalities
    \begin{align}
        P^3&=E_{1,6}, & Q_\omega^3&=\omega E_{1,6}, & PQ_\omega&=0,
        \label{eq:n6_s_table}\\
        U_\theta^3&=\theta E_{1,6}, & U_\theta^2D&=E_{1,6}, & D^2&=0,
        \label{eq:n6_t_table}\\
        U_\theta^3&=\theta E_{1,6}, & U_\theta^2R&=E_{1,6}, & R^2&=E_{1,6}.
        \label{eq:n6_a_table}
    \end{align}
    \item $\mathcal N$ satisfies the conditions of Lemma~\ref{lem:cyclic_vector}, is a maximal commutative nilpotent subalgebra of $M_6(\F)$ of nilpotency index $4$, and $I(\mathcal N)=\{3\}$.
    The subalgebras $\mathcal S(\omega)$ are of independent type, and the subalgebras $\mathcal T_\theta$ and $\mathcal A_\theta$ are of dependent type.
    \item The Kravchuk signature of the subalgebra $\mathcal S(0)$ equals $(1,3,2)$, and that of all the other subalgebras \eqref{eq:n6_algebras} equals $(1,4,1)$.
    \item In $\mathcal S(\omega)$ there are exactly two special subspaces, $\langle\overline P\rangle_\F$ and $\langle\overline{Q_\omega}\rangle_\F$.
    In $\mathcal T_\theta$ and in $\mathcal A_\theta$ the special subspace is unique and equals $\langle\overline D\rangle_\F$ and $\langle\overline R\rangle_\F$, respectively.
\end{enumerate}
\end{lemma}

\begin{proof}
1. Direct multiplication gives
\[
\begin{gathered}
    P^2=E_{1,3}+E_{2,6},
    \qquad
    Q_\omega^2=\omega E_{1,5}+E_{4,6},
    \qquad
    U_\theta^2=E_{1,3}+\theta E_{1,5}+E_{4,6},\\
    U_\theta D=DU_\theta=U_\theta R=RU_\theta=E_{1,5}+E_{2,6},
\end{gathered}
\]
as well as the equalities \eqref{eq:n6_s_table}--\eqref{eq:n6_a_table}.
These equalities imply that the spanning matrices \eqref{eq:n6_algebras} commute pairwise, that their pairwise products lie in $\mathcal N$, and that the products of any four of them are zero.
The linear independence of the spanning matrices is clear from their explicit form.

2. The vectors $Xe_6$, where $X$ ranges over the spanning matrices \eqref{eq:n6_algebras} in the order indicated there, are equal to $e_3,e_2,e_5,e_4,e_1$ for $\mathcal S(\omega)$ and to $e_5,e_4,e_3,e_2,e_1$ for $\mathcal T_\theta$ and $\mathcal A_\theta$.
Together with $e_6$ they form a basis of $\F^6$, so Lemma~\ref{lem:cyclic_vector} applies.
The nilpotency index equals $4$ by item~1.
The first superdiagonal of an element of $\mathcal S(\omega)$ with coefficient $a$ of $P$ and coefficient $b$ of $Q_\omega$ equals $(a,a,0,b,b)$, and the first superdiagonal of an element of $\mathcal T_\theta$ or $\mathcal A_\theta$ with coefficient $a$ of $U_\theta$ equals $(a,a,0,a,a)$.

3. It follows from item~1 that $\operatorname{Ann}\mathcal S(0)=\langle Q_0^2,E_{1,6}\rangle_\F$, and in the remaining cases $\operatorname{Ann}\mathcal N=\langle E_{1,6}\rangle_\F$.
The first entry of the signature equals $1$ by Lemma~\ref{lem:cyclic_vector}, and the third equals the dimension of the annihilator by item~1 of Theorem~\ref{thm:kravchuk}.

4. In all cases $\mathcal N^3=\langle E_{1,6}\rangle_\F$, and $\mathcal N^2$ is spanned by $E_{1,6}$ and the two spanning matrices \eqref{eq:n6_algebras} of degree $2$.
For $w=aP+bQ_\omega$ we have $wP\equiv aP^2$ and $wQ_\omega\equiv bQ_\omega^2$ modulo $\mathcal N^3$, so $\operatorname{rank}L_{\overline w}=1$ if and only if exactly one of the numbers $a,b$ is zero.
For $w=aU_\theta+bD$ we have $wU_\theta\equiv aU_\theta^2+bU_\theta D$ and $wD\equiv aU_\theta D$, so $\operatorname{rank}L_{\overline w}=1$ if and only if $a=0$ and $b\ne0$.
For $\mathcal A_\theta$ the argument is the same with $D$ replaced by $R$ because $R^2\in\mathcal N^3$.
\end{proof}

Throughout the rest of this section, $S\subseteq N_6(\F)$ is a maximal commutative nilpotent subalgebra of nilpotency index $4$ with $I(S)=\{3\}$.
By Lemma~\ref{lem:singleton_normalization}, after conjugation we may assume that for all $X=(x_{r,s})\in S$
\begin{equation}
\label{eq:n6_normal_form}
\begin{gathered}
    x_{1,2}=x_{2,3}=u(X),
    \qquad
    x_{3,4}=0,
    \qquad
    x_{4,5}=x_{5,6}=v(X),\\
    x_{2,4}=x_{3,5}=0,
\end{gathered}
\end{equation}
where $u,v$ are nonzero linear functionals on $S$.
It follows from \eqref{eq:n6_normal_form} that in a product of three matrices in $S$ only the entry at the position $(1,6)$ can be nonzero.
We first consider subalgebras of independent type.

\begin{proposition}
\label{prop:n6_independent}
Let $S$ be of independent type.
Then $\dim_\F S=5$ and $S$ is conjugate to one of the subalgebras
\[
    \mathcal S(\omega),\quad \omega\in\F,
    \qquad
    \varphi(\mathcal S(0)).
\]
The subalgebras $\mathcal S(0)$ and $\varphi(\mathcal S(0))$ are not conjugate to each other or to any of the subalgebras $\mathcal S(\omega)$, $\omega\in\F^*$, and for $\omega_1,\omega_2\in\F^*$
\begin{equation}
\label{eq:n6_s_conjugacy}
    \mathcal S(\omega_1)\sim\mathcal S(\omega_2)
    \quad\Longleftrightarrow\quad
    \frac{\omega_2}{\omega_1}\in(\F^*)^3
    \quad\text{or}\quad
    \omega_1\omega_2\in(\F^*)^3.
\end{equation}
\end{proposition}

\begin{proof}
Put $a(X)=x_{1,4}$, $b(X)=x_{2,5}$, and $c(X)=x_{3,6}$.
In view of \eqref{eq:n6_normal_form}, the equalities $(XY-YX)_{1,5}=0$ and $(XY-YX)_{2,6}=0$ for $X,Y\in S$ take the form
\begin{align}
    u(X)b(Y)-u(Y)b(X)+a(X)v(Y)-a(Y)v(X)&=0,
    \label{eq:n6_comm_15}\\
    u(X)c(Y)-u(Y)c(X)+b(X)v(Y)-b(Y)v(X)&=0.
    \label{eq:n6_comm_26}
\end{align}
Substituting $X\in\ker u\cap\ker v$ and using the linear independence of $u$ and $v$, we obtain $a(X)=b(X)=c(X)=0$.
Consequently, $a,b,c\in\langle u,v\rangle_\F$.
We write $b=\lambda u+\zeta v$, where $\lambda,\zeta\in\F$.
Then it follows from \eqref{eq:n6_comm_15} and \eqref{eq:n6_comm_26} that
\[
    a=-\zeta u+\rho v,
    \qquad
    c=\eta u-\lambda v
\]
for some $\rho,\eta\in\F$.
For $X,Y,Z\in S$ this gives
\begin{equation}
\label{eq:n6_triple}
\begin{aligned}
    (XYZ)_{1,6}
    &=u(X)u(Y)c(Z)+u(X)b(Y)v(Z)+a(X)v(Y)v(Z)\\
    &=\eta\,u(X)u(Y)u(Z)+\rho\,v(X)v(Y)v(Z).
\end{aligned}
\end{equation}
Since the nilpotency index of $S$ equals $4$, we have $S^3=\langle E_{1,6}\rangle_\F$ and $(\eta,\rho)\ne(0,0)$.

Now put
\[
    d(X)=x_{2,6}-\zeta x_{4,6}-\eta x_{1,3},
    \qquad
    e(X)=x_{1,5}-\lambda x_{1,3}-\rho x_{4,6}.
\]
The equality $(XY-YX)_{1,6}=0$ takes the form
\[
    u(X)d(Y)-u(Y)d(X)+e(X)v(Y)-e(Y)v(X)=0,
\]
and the same argument gives $d=\kappa u+\theta v$, $e=-\theta u+\xi v$ for some $\kappa,\theta,\xi\in\F$.
Consequently, every matrix $X\in S$ has the form
\[
    X=u(X)U+v(X)V+x_{1,3}U'+x_{4,6}V'+x_{1,6}E_{1,6},
\]
where
\[
\begin{aligned}
    U&=E_{1,2}+E_{2,3}-\zeta E_{1,4}+\lambda E_{2,5}+\eta E_{3,6}-\theta E_{1,5}+\kappa E_{2,6},\\
    V&=E_{4,5}+E_{5,6}+\rho E_{1,4}+\zeta E_{2,5}-\lambda E_{3,6}+\xi E_{1,5}+\theta E_{2,6},\\
    U'&=E_{1,3}+\lambda E_{1,5}+\eta E_{2,6},
    \qquad
    V'=E_{4,6}+\rho E_{1,5}+\zeta E_{2,6}.
\end{aligned}
\]
Direct multiplication shows that
\begin{equation}
\label{eq:n6_independent_table}
    U^2=U'+\kappa E_{1,6},
    \qquad
    UU'=\eta E_{1,6},
    \qquad
    V^2=V'+\xi E_{1,6},
    \qquad
    VV'=\rho E_{1,6},
\end{equation}
and the remaining products of the matrices $U,V,U',V',E_{1,6}$ are zero.
Therefore,
\[
    \langle U,V,U',V',E_{1,6}\rangle_\F
\]
is a commutative subalgebra of $N_6(\F)$ containing $S$.
By maximality, $S$ coincides with it, and $\dim_\F S=5$.

It follows from \eqref{eq:n6_independent_table} that the matrices $U,U^2,V,V^2,E_{1,6}$ form a basis of $S$, and that $UV=0$, $U^3=\eta E_{1,6}$, and $V^3=\rho E_{1,6}$.
If $\eta\ne0$, then in view of \eqref{eq:n6_s_table} the correspondence $U\mapsto P$, $V\mapsto Q_\omega$ with $\omega=\rho/\eta$ extends to an isomorphism $S\simeq\mathcal S(\omega)$.
If $\eta=0$, then $\rho\ne0$, and the correspondence $V\mapsto P$, $U\mapsto Q_0$ extends to an isomorphism $S\simeq\mathcal S(0)$.
Let $S\simeq\mathcal S(\omega)$, where $\omega\ne0$.
Then the annihilator of $S$ is one-dimensional, by item~1 of Theorem~\ref{thm:kravchuk} the signature of $S$ equals $(1,4,1)$, and $S\sim\mathcal S(\omega)$ by item~3 of the same theorem and Lemma~\ref{lem:n6_representatives}.
Let $S\simeq\mathcal S(0)$.
Then the annihilator of $S$ is two-dimensional, and the signature of $S$ equals $(1,3,2)$ or $(2,3,1)$.
In the first case $S\sim\mathcal S(0)$.
In the second case the signature of the subalgebra $\varphi(S)\simeq S$ equals $(1,3,2)$, so $\varphi(S)\sim\mathcal S(0)$ and $S\sim\varphi(\mathcal S(0))$.

The subalgebras $\mathcal S(0)$, $\varphi(\mathcal S(0))$, and $\mathcal S(\omega)$, $\omega\ne0$, have pairwise distinct signatures $(1,3,2)$, $(2,3,1)$, and $(1,4,1)$ and are therefore not conjugate.
It remains to prove \eqref{eq:n6_s_conjugacy}.
By Lemmas~\ref{lem:cyclic_vector} and~\ref{lem:n6_representatives}, the subalgebras $\mathcal S(\omega_1)$ and $\mathcal S(\omega_2)$ are conjugate if and only if they are isomorphic.
Let $\psi:\mathcal S(\omega_1)\to\mathcal S(\omega_2)$ be an isomorphism.
By item~4 of Lemma~\ref{lem:n6_representatives} it either preserves the two special subspaces or interchanges them.
In the first case $\psi(P)=aP+Y_1$ and $\psi(Q_{\omega_1})=bQ_{\omega_2}+Y_2$, where $a,b\in\F^*$ and $Y_1,Y_2\in\mathcal S(\omega_2)^2$.
Since the products of four elements are zero, \eqref{eq:n6_s_table} gives $\psi(E_{1,6})=\psi(P)^3=a^3E_{1,6}$ and $\omega_1\psi(E_{1,6})=\psi(Q_{\omega_1})^3=b^3\omega_2E_{1,6}$, whence $\omega_2/\omega_1=(a/b)^3$.
In the second case $\psi(P)=aQ_{\omega_2}+Y_1$ and $\psi(Q_{\omega_1})=bP+Y_2$, and similarly we obtain $\psi(E_{1,6})=a^3\omega_2E_{1,6}$ and $\omega_1\psi(E_{1,6})=b^3E_{1,6}$, whence $\omega_1\omega_2=(b/a)^3$.
Conversely, if $\omega_2=s^3\omega_1$, where $s\in\F^*$, then the correspondence $P\mapsto P$, $Q_{\omega_1}\mapsto s^{-1}Q_{\omega_2}$ extends to an isomorphism, and if $\omega_1\omega_2=s^3$, then the correspondence $P\mapsto Q_{\omega_2}$, $Q_{\omega_1}\mapsto sP$ extends to an isomorphism.
In both cases this is verified by means of the equalities \eqref{eq:n6_s_table}.
\end{proof}

We pass to subalgebras of dependent type.
In this case $v=\gamma u$ for some $\gamma\in\F^*$, and after conjugation by the matrix $\operatorname{diag}(1,1,1,1,\gamma,\gamma^2)$, which preserves \eqref{eq:n6_normal_form}, we may assume that $u=v=t$.
Thus, every matrix $X\in S$ has the form
\begin{equation}
\label{eq:n6_dependent_form}
    X=
    \begin{pmatrix}
        0&t&x_{1,3}&x_{1,4}&x_{1,5}&x_{1,6}\\
        0&0&t&0&x_{2,5}&x_{2,6}\\
        0&0&0&0&0&x_{3,6}\\
        0&0&0&0&t&x_{4,6}\\
        0&0&0&0&0&t\\
        0&0&0&0&0&0
    \end{pmatrix},
    \qquad t=t(X).
\end{equation}
Put $a(X)=x_{1,3}$, $b(X)=x_{4,6}$, $d(X)=x_{2,5}$, and $\ell=a-b$.
The equalities $(XY-YX)_{1,5}=0$ and $(XY-YX)_{2,6}=0$ show that the functionals $x_{1,4}-x_{2,5}$ and $x_{3,6}-x_{2,5}$ are proportional to $t$.
Consequently, there exist $\lambda,\zeta\in\F$ such that
\begin{equation}
\label{eq:n6_lambda_mu}
    x_{1,4}=d(X)+\lambda t(X),
    \qquad
    x_{3,6}=d(X)-\zeta t(X),
    \qquad X\in S.
\end{equation}
In view of \eqref{eq:n6_lambda_mu}, the equality $(XY-YX)_{1,6}=0$ takes the form
\begin{equation}
\label{eq:n6_main_relation}
    \ell(X)d(Y)-\ell(Y)d(X)+q(X)t(Y)-q(Y)t(X)=0,
    \qquad X,Y\in S,
\end{equation}
where $q(X)=x_{1,5}-x_{2,6}-\zeta a(X)-\lambda b(X)$, and for $X,Y,Z\in S$ we have
\begin{equation}
\label{eq:n6_dependent_triple}
\begin{aligned}
    (XYZ)_{1,6}
    ={}&d(X)t(Y)t(Z)+t(X)d(Y)t(Z)+t(X)t(Y)d(Z)\\
    &+(\lambda-\zeta)t(X)t(Y)t(Z).
\end{aligned}
\end{equation}

\begin{proposition}
\label{prop:n6_dependent}
Let $S$ be of dependent type.
Then $\dim_\F S=5$ and $S$ is conjugate to one of the subalgebras $\mathcal T_\theta$, $\mathcal A_\theta$, $\theta\in\F$.
Moreover, the following assertions hold.
\begin{enumerate}
    \item If $\operatorname{char}\F\ne3$, then $\mathcal T_\theta\sim\mathcal T_0$ and $\mathcal A_\theta\sim\mathcal A_0$ for every $\theta\in\F$.
    \item If $\operatorname{char}\F=3$, then $\mathcal T_\theta\sim\mathcal T_1$ for every $\theta\in\F^*$, and the subalgebras $\mathcal T_0$ and $\mathcal T_1$ are not conjugate.
    \item If $\operatorname{char}\F\ne2$, then $\mathcal A_\theta\sim\mathcal T_\theta$ for every $\theta\in\F$.
    \item If $\operatorname{char}\F=2$, then the subalgebras $\mathcal A_0$ and $\mathcal T_0$ are not conjugate.
\end{enumerate}
In particular, $S$ is conjugate to exactly one of the subalgebras in the following list.
For $\operatorname{char}\F\ne2,3$ the list consists of $\mathcal T_0$, for $\operatorname{char}\F=3$ it consists of $\mathcal T_0$ and $\mathcal T_1$, and for $\operatorname{char}\F=2$ it consists of $\mathcal T_0$ and $\mathcal A_0$.
\end{proposition}

\begin{proof}
Put $K=\ker t$ and consider two cases.

\emph{Case 1.} Let the functional $\ell$ vanish on $K$.
Then $\ell=\varepsilon t$ for some $\varepsilon\in\F$.
Conjugation by the matrix $E-\varepsilon E_{1,2}$ replaces $x_{1,j}$ by $x_{1,j}-\varepsilon x_{2,j}$ and does not change the other entries of a matrix $X\in S$.
It preserves \eqref{eq:n6_dependent_form} and \eqref{eq:n6_lambda_mu} and replaces $\ell$ by $\ell-\varepsilon t$, so in what follows we assume that $a=b$ on $S$.
Then for every matrix $X\in S$
\[
    XD=DX=t(X)(E_{1,5}+E_{2,6})+a(X)E_{1,6}.
\]
Since $D^2=0$, the subalgebra generated by $S$ and $D$ is commutative and nilpotent, and by maximality $D\in S$.
Since $t(D)=0$ and $d(D)=1$, there exists a matrix $U\in S$ such that $t(U)=1$ and $d(U)=0$.
For this matrix $UD=E_{1,5}+E_{2,6}+a(U)E_{1,6}$ and $U^2D=E_{1,6}$, and it follows from \eqref{eq:n6_dependent_triple} that $U^3=\theta E_{1,6}$, where $\theta=\lambda-\zeta$.
The vectors $Xe_6$ for $X=U^2D,UD,D,U^2,U$ have the form
\[
    e_1,
    \qquad e_2+a(U)e_1,
    \qquad e_3,
    \qquad e_4+w_1,
    \qquad e_5+w_2,
\]
where $w_1\in\langle e_1,e_2\rangle_\F$ and $w_2\in\langle e_1,\ldots,e_4\rangle_\F$.
Together with the vector $e_6=Ee_6$ they form a basis of $\F^6$.
Therefore, the subalgebra
\[
    S'=\langle U,U^2,D,UD,U^2D\rangle_\F\subseteq S
\]
satisfies the conditions of Lemma~\ref{lem:cyclic_vector}.
Consequently, it is maximal, and $S=S'$.
Comparison with \eqref{eq:n6_t_table} shows that the correspondence $U\mapsto U_\theta$, $D\mapsto D$ extends to an isomorphism $S\simeq\mathcal T_\theta$, and $S\sim\mathcal T_\theta$ by Lemmas~\ref{lem:cyclic_vector} and~\ref{lem:n6_representatives}.

\emph{Case 2.} Let the restriction of $\ell$ to $K$ be nonzero.
For $X,Y\in K$ the equality \eqref{eq:n6_main_relation} takes the form $\ell(X)d(Y)=\ell(Y)d(X)$, so $d=\delta\ell$ on $K$ for some $\delta\in\F$.
Hence, $d=\delta\ell+ct$ on $S$ for some $c\in\F$.
Substituting this equality into \eqref{eq:n6_main_relation}, we find that the functional $q+c\ell$ is proportional to $t$, that is, $q=-c\ell+\kappa t$ for some $\kappa\in\F$.
Thus, every matrix $X\in S$ has the form
\[
    X=t(X)U+a(X)R'+b(X)W'+x_{2,6}(E_{1,5}+E_{2,6})+x_{1,6}E_{1,6},
\]
where
\[
\begin{aligned}
    U&=E_{1,2}+E_{2,3}+E_{4,5}+E_{5,6}+(c+\lambda)E_{1,4}+cE_{2,5}+(c-\zeta)E_{3,6}+\kappa E_{1,5},\\
    R'&=E_{1,3}+\delta D+(\zeta-c)E_{1,5},
    \qquad
    W'=E_{4,6}-\delta D+(\lambda+c)E_{1,5}.
\end{aligned}
\]
Direct multiplication shows that the linear span $S'$ of the matrices $U$, $R'$, $W'$, $E_{1,5}+E_{2,6}$, $E_{1,6}$ is a commutative subalgebra and that
\begin{equation}
\label{eq:n6_case2_table}
\begin{gathered}
    U^2=R'+W'+(2c-\zeta)(E_{1,5}+E_{2,6})+\kappa E_{1,6},
    \qquad
    UR'=\delta(E_{1,5}+E_{2,6}),\\
    R'^2=U^2R'=\delta E_{1,6},
    \qquad
    U^3=(3c+\lambda-\zeta)E_{1,6}.
\end{gathered}
\end{equation}
By maximality, $S=S'$ and $\dim_\F S=5$.

We show that $\delta\ne0$.
If $\delta=0$, then the matrix
\[
    C_0=(c+\lambda)E_{2,3}-(c+\lambda)(c-\zeta)E_{2,5}-E_{4,3}+(c-\zeta)E_{4,5}
\]
commutes with all matrices in $S$, and $C_0^2=0$.
The subalgebra generated by $S$ and $C_0$ is commutative and is generated by nilpotent matrices, so it is nilpotent.
It strictly contains $S$ because $C_0\notin N_6(\F)$, which contradicts the maximality of $S$.

Thus, $\delta\ne0$.
It follows from \eqref{eq:n6_case2_table} that the vectors $Xe_6$ for $X=U^2R',UR',R',U^2,U$ have the form
\[
    \delta e_1,
    \qquad \delta e_2,
    \qquad \delta e_3,
    \qquad e_4+w_1,
    \qquad e_5+(c-\zeta)e_3,
\]
where $w_1\in\langle e_1,e_2\rangle_\F$.
Together with the vector $e_6=Ee_6$ they form a basis of $\F^6$.
Therefore, the matrices $U,U^2,R',UR',U^2R'$ form a basis of $S$, and $S$ satisfies the conditions of Lemma~\ref{lem:cyclic_vector}.
Put $\theta=(3c+\lambda-\zeta)/\delta$.
Comparison of \eqref{eq:n6_case2_table} with \eqref{eq:n6_a_table} shows that the correspondence $U\mapsto U_\theta$, $R'\mapsto R$ extends to an isomorphism $S\simeq\mathcal A_\theta$, and hence $S\sim\mathcal A_\theta$.

We prove assertions 1--4.
By Lemmas~\ref{lem:cyclic_vector} and~\ref{lem:n6_representatives}, conjugacy is equivalent to isomorphism for the subalgebras $\mathcal T_\theta$ and $\mathcal A_\theta$.
Let $\theta,\theta'\in\F$, $a,c\in\F^*$, and $b\in\F$.
In the algebra $\mathcal T_{\theta'}$ the elements $\widetilde U=aU_{\theta'}+bD$ and $\widetilde D=cD$ satisfy the equalities
\[
    \widetilde D^2=0,
    \qquad
    \widetilde U^2\widetilde D=a^2cE_{1,6},
    \qquad
    \widetilde U^3=a^2(a\theta'+3b)E_{1,6}.
\]
Therefore, for $a\theta'+3b=c\theta$ the correspondence $U_\theta\mapsto\widetilde U$, $D\mapsto\widetilde D$ extends to an isomorphism $\mathcal T_\theta\simeq\mathcal T_{\theta'}$.
Similarly, in the algebra $\mathcal A_{\theta'}$ the elements $\widetilde U=U_{\theta'}+bR$ and $R$ satisfy the equalities $R^2=\widetilde U^2R=E_{1,6}$ and $\widetilde U^3=(\theta'+3b)E_{1,6}$, so $\mathcal A_\theta\simeq\mathcal A_{\theta'}$ for $\theta=\theta'+3b$.
If $\operatorname{char}\F\ne3$, it suffices to put $a=c=1$ and $b=(\theta-\theta')/3$, which proves the first assertion.
If $\operatorname{char}\F=3$ and $\theta,\theta'\ne0$, it suffices to put $a=\theta$, $c=\theta'$, and $b=0$.
In addition, in characteristic $3$ the cube of a sum of commuting matrices equals the sum of their cubes, so $X^3=0$ for all $X\in\mathcal T_0$, whereas $U_1^3=E_{1,6}\ne0$ in $\mathcal T_1$.
Consequently, $\mathcal T_0\not\simeq\mathcal T_1$, and the second assertion is proved.

Let $\operatorname{char}\F\ne2$.
In the algebra $\mathcal T_\theta$ the element $\widetilde R=D+(1/2)U_\theta^2$ satisfies the equalities $\widetilde R^2=U_\theta^2\widetilde R=E_{1,6}$, so the correspondence $U_\theta\mapsto U_\theta$, $R\mapsto\widetilde R$ extends to an isomorphism $\mathcal A_\theta\simeq\mathcal T_\theta$.

Let $\operatorname{char}\F=2$, and let $\mathcal N$ be one of the algebras $\mathcal T_0$, $\mathcal A_0$.
By item~4 of Lemma~\ref{lem:n6_representatives} the special subspace in $\mathcal N$ is unique.
Every representative $w$ of a nonzero element of it has the form $w=sD+Y$ in the case of $\mathcal T_0$ and $w=sR+Y$ in the case of $\mathcal A_0$, where $s\in\F^*$ and $Y\in\mathcal N^2$.
Since $\operatorname{char}\F=2$ and $Y^2=0$, in the first case $w^2=s^2D^2=0$, and in the second case $w^2=s^2R^2\ne0$.
An isomorphism takes a special subspace to a special one, so $\mathcal A_0\not\simeq\mathcal T_0$.

The last assertion of the proposition follows from assertions 1--4.
\end{proof}

We collect the results for $n=6$ in a single statement.
We define an equivalence relation on $\F^*$ by setting $\omega_1\asymp\omega_2$ if $\omega_2/\omega_1\in(\F^*)^3$ or $\omega_1\omega_2\in(\F^*)^3$.
In other words, $\omega_1\asymp\omega_2$ if and only if the images of $\omega_1$ and $\omega_2$ in the group $\F^*/(\F^*)^3$ are equal or mutually inverse.
We denote by $\Omega_\F\subseteq\F^*$ a system of representatives of the classes of this relation.

\begin{theorem}
\label{thm:n6_classification}
Let $\F$ be an arbitrary field, and let $S\subseteq M_6(\F)$ be a maximal commutative nilpotent subalgebra of nilpotency index $4$ that is conjugate to some subalgebra $S'\subseteq N_6(\F)$ with a singleton set $I(S')=\{i\}$.
Then $\dim_\F S=5$, and $S$ is conjugate to exactly one of the subalgebras in Table~\textup{\ref{tab:n6}}, which also gives the Kravchuk signature, the admissible values of $i$, and the type of the subalgebra $S'$ in the sense of Definition~\textup{\ref{defn:type}}.
Moreover, $\mathcal S(0)\sim\mathcal R(0,0,1)$.
\end{theorem}

\begin{table}[htbp]
\centering
\caption{Representatives of the conjugacy classes in Theorem~\ref{thm:n6_classification}.}
\label{tab:n6}
\renewcommand{\arraystretch}{1.15}
\begin{tabularx}{\linewidth}{@{}>{\raggedright\arraybackslash}Xlll@{}}
\toprule
Subalgebra & Signature & Values of $i$ & Type of realization\\
\midrule
$\mathcal R(0,0,0)$ & $(1,3,2)$ & $i=2$ & dependent\\
$\varphi(\mathcal R(0,0,0))$ & $(2,3,1)$ & $i=4$ & dependent\\
$\mathcal S(0)$ & $(1,3,2)$ & $i=2$ or $i=3$ & independent\\
$\varphi(\mathcal S(0))$ & $(2,3,1)$ & $i=4$ or $i=3$ & independent\\
$\mathcal S(\omega)$, $\omega\in\Omega_\F$ & $(1,4,1)$ & $i=3$ & independent\\
$\mathcal T_0$, and also $\mathcal T_1$ for $\operatorname{char}\F=3$ and $\mathcal A_0$ for $\operatorname{char}\F=2$ & $(1,4,1)$ & $i=3$ & dependent\\
\bottomrule
\end{tabularx}
\end{table}

\begin{proof}
Replacing $S$ by a conjugate subalgebra, we assume that $S\subseteq N_6(\F)$ and $I(S)=\{i\}$, where $i\in\{2,3,4\}$ by Lemma~\ref{lem:singleton_normalization}.
If $i=2$, then by Proposition~\ref{prop:singleton_i2_classification} the subalgebra $S$ is conjugate to $\mathcal R(0,0,0)$ in the case of dependent type and to $\mathcal R(0,0,1)$ in the case of independent type, and both realizations exist.
The case $i=4$ is reduced to the previous one by applying $\varphi$.
If $i=3$, then the assertion on the form of $S$ follows from Propositions~\ref{prop:n6_independent} and~\ref{prop:n6_dependent}, and the existence of the realizations follows from Lemma~\ref{lem:n6_representatives} because $\varphi$ preserves the type and $I(\varphi(\mathcal S(0)))=\{3\}$ in view of \eqref{eq:phi_i}.

We prove that $\mathcal S(0)\sim\mathcal R(0,0,1)$.
In the algebra $\mathcal S(0)$ the elements $x=P+Q_0$ and $y=Q_0$ satisfy the equalities $x^4=0$, $x^2y=0$, and $y^2=xy$, that is, the relations \eqref{eq:singleton_c_presentation} for $m=4$, $\alpha=\kappa=0$, and $\delta=1$.
Since $x$ and $y$ generate $\mathcal S(0)$ and $\dim_\F\mathcal S(0)=5$, Lemma~\ref{lem:singleton_c_presentation}, which is applicable for $m=4$ and $\alpha=\kappa=0$ (see the beginning of Section~\ref{sec:edge}), gives $\mathcal S(0)\simeq\mathcal C(0,0,1)$.
The first entries of the signatures of the subalgebras $\mathcal S(0)$ and $\mathcal R(0,0,1)$ equal $1$, so they are conjugate by item~3 of Theorem~\ref{thm:kravchuk}.

It remains to verify that the subalgebras in Table~\ref{tab:n6} are pairwise nonconjugate.
Subalgebras with different signatures are not conjugate.
The subalgebras $\mathcal R(0,0,0)$ and $\mathcal R(0,0,1)$ are not conjugate by Proposition~\ref{prop:singleton_i2_classification}, and the same is true for their images under $\varphi$.
The subalgebras $\mathcal S(\omega)$, $\omega\ne0$, are not conjugate to the subalgebras $\mathcal T_\theta$ and $\mathcal A_\theta$ because they have different numbers of special subspaces (Lemma~\ref{lem:n6_representatives}).
The remaining assertions on nonconjugacy are contained in Propositions~\ref{prop:n6_independent} and~\ref{prop:n6_dependent}.
\end{proof}

\begin{remark}
\label{rem:n6_comparison}
Over an algebraically closed field $\Omega_\F=\{1\}$, and Theorem~\ref{thm:n6_classification} gives six conjugacy classes for $\operatorname{char}\F\ne2,3$ and seven classes for $\operatorname{char}\F=2$ or $\operatorname{char}\F=3$.
For $\F=\mathbb C$ these are six of the fourteen classes in \cite[Chap.~3, \S~2, Theorem~2]{Suprunenko2003}.
In particular, a comparison of the signatures, the dimensions of the squares, and the numbers of special subspaces shows that the four classes corresponding to the value $i=3$ have, in the notation of the table for $n=6$ in \cite[Chap.~3, \S~2]{Suprunenko2003}, the form
\[
    \mathcal S(1)\sim N_2,
    \qquad
    \mathcal T_0\sim N_3,
    \qquad
    \varphi(\mathcal S(0))\sim N_5,
    \qquad
    \mathcal S(0)\sim N_8.
\]
\end{remark}

The limits of the singleton case are illustrated by Example~2.4 in \cite{Song2003}.
The radical $J$ of the subalgebra of $M_6(\F)$ given there has the basis $a,a^2,a^3,x,y$, where $a^4=ax=ay=xy=0$ and $x^2=y^2=a^3$.
Hence, $\dim_\F J/J^2=3$, whereas for every algebra in Theorem~\ref{thm:n6_classification} the corresponding dimension equals two.
For $\F=\mathbb C$ the matrices of this example coincide with the representative $N_{14}$ in the same table.

\section{The case \texorpdfstring{$n=5$}{n = 5}}
\label{sec:n5}
For $n=5$ the nilpotency index $n-2$ equals $3$.
Lemma~\ref{lem:singleton_normalization} and the results based on it do not apply in this case.
However, Theorem~\ref{thm:kravchuk} makes it possible to obtain a classification directly, and moreover for all maximal commutative nilpotent subalgebras of nilpotency index $3$ in $M_5(\F)$ without any assumptions on the set $I(S)$.

To state the result we need the following notation (see \cite{Lam2005} and, for fields of characteristic $2$, also \cite{EKM2008}).

\begin{notation}
\label{notn:n5_forms}
We denote by $\mathfrak B_r(\F)$ the set of similarity classes of nondegenerate symmetric bilinear forms on $\F^r$.
Forms $B_1$ and $B_2$ are called \emph{similar} if there exist $T\in\GL_r(\F)$ and $s\in\F^*$ such that $B_2(Tx,Ty)=sB_1(x,y)$ for all $x,y\in\F^r$.
We denote by $\mathfrak Q_2(\F)$ the set of classes of nonzero binary quadratic forms $a\xi^2+b\xi\eta+c\eta^2$ over $\F$ up to an invertible linear change of variables and multiplication of the form by an element of $\F^*$.
\end{notation}

We introduce representatives of the conjugacy classes.
Put
\begin{equation}
\label{eq:n5_k_p}
\begin{aligned}
    \mathcal K&=\langle E_{1,3}+E_{3,4},\ E_{1,4},\ E_{1,5},\ E_{2,4},\ E_{2,5}\rangle_\F,\\
    \mathcal P&=\langle E_{1,4}+E_{4,5},\ E_{1,5},\ E_{2,5},\ E_{3,5}\rangle_\F.
\end{aligned}
\end{equation}
For a nondegenerate symmetric matrix $G=(g_{j,k})$ of order $2$ put
\begin{equation}
\label{eq:n5_h}
\begin{gathered}
    H_1=g_{1,1}E_{1,3}+g_{1,2}E_{1,4}+E_{3,5},
    \qquad
    H_2=g_{1,2}E_{1,3}+g_{2,2}E_{1,4}+E_{4,5},\\
    \mathcal H_G=\langle H_1,H_2,E_{1,5},E_{2,5}\rangle_\F.
\end{gathered}
\end{equation}
For $\kappa,\delta\in\F$ put
\begin{equation}
\label{eq:n5_q}
\begin{gathered}
    T_1=E_{1,3}+E_{2,4}+E_{3,5},
    \qquad
    T_2=E_{2,3}+\kappa E_{1,4}+\delta E_{2,4}+E_{4,5},\\
    \mathcal Q_{\kappa,\delta}=\langle T_1,T_2,E_{1,5},E_{2,5}\rangle_\F.
\end{gathered}
\end{equation}
Finally, for a nondegenerate symmetric matrix $G=(g_{j,k})$ of order $3$ put
\begin{equation}
\label{eq:n5_g}
    W_j=E_{j+1,5}+\sum_{k=1}^{3}g_{j,k}E_{1,k+1},
    \quad j=1,2,3,
    \qquad
    \mathcal G_G=\langle W_1,W_2,W_3,E_{1,5}\rangle_\F.
\end{equation}

\begin{theorem}
\label{thm:n5_classification}
Let $\F$ be an arbitrary field, and let $S\subseteq M_5(\F)$ be a maximal commutative nilpotent subalgebra of nilpotency index $3$.
Then $S$ is conjugate to one of the following subalgebras.
\begin{enumerate}
    \item The subalgebra $\mathcal K$ of dimension $5$ with Kravchuk signature $(2,1,2)$.
    \item The subalgebra $\mathcal P$ with signature $(1,1,3)$ or the subalgebra $\varphi(\mathcal P)$ with signature $(3,1,1)$.
    \item The subalgebra $\mathcal H_G$ with signature $(1,2,2)$ or the subalgebra $\varphi(\mathcal H_G)$ with signature $(2,2,1)$, where $G$ is a nondegenerate symmetric matrix of order $2$.
    \item The subalgebra $\mathcal Q_{\kappa,\delta}$ with signature $(1,2,2)$ or the subalgebra $\varphi(\mathcal Q_{\kappa,\delta})$ with signature $(2,2,1)$, where $\kappa,\delta\in\F$.
    \item The subalgebra $\mathcal G_G$ with signature $(1,3,1)$, where $G$ is a nondegenerate symmetric matrix of order $3$.
\end{enumerate}
All the listed subalgebras are maximal commutative nilpotent subalgebras of $M_5(\F)$ of nilpotency index $3$, and the subalgebras in items 2--5 have dimension $4$.
Subalgebras from different items are not conjugate, nor are subalgebras from the same item with different signatures.
The subalgebras $\mathcal H_{G_1}$ and $\mathcal H_{G_2}$, as well as $\mathcal G_{G_1}$ and $\mathcal G_{G_2}$, are conjugate if and only if the bilinear forms with matrices $G_1$ and $G_2$ are similar.
The subalgebras $\mathcal Q_{\kappa_1,\delta_1}$ and $\mathcal Q_{\kappa_2,\delta_2}$ are conjugate if and only if the quadratic forms $\eta^2-\delta_j\xi\eta-\kappa_j\xi^2$, $j=1,2$, belong to the same class in $\mathfrak Q_2(\F)$, and every class in $\mathfrak Q_2(\F)$ contains a form of this kind.
The same criteria hold for the images of these subalgebras under $\varphi$.
\end{theorem}

\begin{proof}
Let $(\nu,\,5-\nu-\mu,\,\mu)$ be the Kravchuk signature of the subalgebra $S$.
All three entries of the signature are positive (see \cite[Chap.~2, \S~5]{Suprunenko2003}).
The antiautomorphism $\varphi$ interchanges the first and third entries of the signature, so it suffices to consider the signatures $(1,1,3)$, $(1,2,2)$, $(1,3,1)$, and $(2,1,2)$.

First let $\nu=1$.
By Theorem~\ref{thm:kravchuk} we have $\dim_\F S=4$, the subalgebra $S$ is conjugate to its regular representation, the ideal $A=\operatorname{Ann}S$ has dimension $\mu$, and two such subalgebras are conjugate if and only if they are isomorphic.
Since $S^3=(0)$, we have $(0)\ne S^2\subseteq A$.
Put $V=S/A$.
The multiplication in $S$ induces a symmetric bilinear map $\beta:V\times V\to A$, $\beta(\overline x,\overline y)=xy$, and the subspace $S^2$ is the linear span of the set $\beta(V,V)$.
Let $x\in S$ and $\beta(\overline x,V)=(0)$.
Since $xA=(0)$, this implies that $xS=(0)$.
Consequently, $x\in A$, that is, $\overline x=0$ in $V$.
Conversely, let $V\ne(0)$ and $A$ be finite-dimensional vector spaces over $\F$, and let $\beta:V\times V\to A$ be a symmetric bilinear map for which $\beta(v,V)=(0)$ implies $v=0$.
Then the space $V\oplus A$ with the multiplication $(v+a)(v'+a')=\beta(v,v')$ is a commutative algebra.
Its square equals the linear span of the set $\beta(V,V)\subseteq A$, and its annihilator equals $A$ because an element $v+a$ annihilates the algebra if and only if $\beta(v,V)=(0)$.
The nilpotency index of this algebra equals $3$.
Indeed, the product of any three of its elements is zero because the product of two elements lies in $A$ and $A$ annihilates the whole algebra.
On the other hand, the square of the algebra is nonzero because $V\ne(0)$ and $\beta(v,V)=(0)$ implies $v=0$.

If $\mu=3$, then $V=\langle\overline x\rangle_\F$ and $x^2\ne0$.
We complete $x,x^2$ by elements $z_1,z_2\in A$ to a basis of $S$.
All products of basis elements except $x^2$ are zero, and the regular representation of $S$ in the basis $x^2,z_1,z_2,x,\mathbf 1$ coincides with $\mathcal P$.

If $\mu=1$, then $S^2=A=\langle w\rangle_\F$ and $\beta(\overline x,\overline y)=B(\overline x,\overline y)w$, where $B$ is a nondegenerate symmetric bilinear form on the three-dimensional space $V$.
An isomorphism of two such algebras induces a similarity of the corresponding forms, and conversely, a similarity of forms extends to an isomorphism of algebras.
If $x_1,x_2,x_3\in S$ are representatives of a basis of $V$ in which the form $B$ has the matrix $G$, then the regular representation of $S$ in the basis $w,x_1,x_2,x_3,\mathbf 1$ coincides with $\mathcal G_G$.

Let $\mu=2$.
Then $\dim_\F V=2$.
If $\dim_\F S^2=1$, then $S^2=\langle w\rangle_\F$, and, as in the previous case, the isomorphism class of $S$ is determined by the similarity class of a nondegenerate form $B$ on $V$.
If $z$ completes $w$ to a basis of $A$, and $x_1,x_2\in S$ are representatives of a basis of $V$ in which the form $B$ has the matrix $G$, then the regular representation of $S$ in the basis $w,z,x_1,x_2,\mathbf 1$ coincides with $\mathcal H_G$.
If $\dim_\F S^2=2$, then $S^2=A$, and for representatives $x,y\in S$ of a basis of $V$ the elements $x^2,xy,y^2$ span $A$.
Therefore, there is a relation $c_1x^2+c_2xy+c_3y^2=0$ among them, which is unique up to proportionality.
Under a change of basis of $V$ the form $c_1\xi^2+c_2\xi\eta+c_3\eta^2$ undergoes an invertible linear change of variables, and the isomorphism class of $S$ is determined by its class in $\mathfrak Q_2(\F)$.
Conversely, every nonzero form arises in this way.
By a change of basis we can achieve $c_3\ne0$.
Indeed, if $c_1\ne0$, it suffices to interchange $x$ and $y$, and if $c_1=c_3=0$, it suffices to replace $x$ by $x+y$.
Then $y^2=\kappa x^2+\delta xy$ for some $\kappa,\delta\in\F$, the elements $x^2,xy$ form a basis of $A$, and the regular representation of $S$ in the basis $x^2,xy,x,y,\mathbf 1$ coincides with $\mathcal Q_{\kappa,\delta}$.

Now let the signature be equal to $(2,1,2)$.
Put $K=\bigcap_{X\in S}\ker X$ and $I=\sum_{X\in S}\operatorname{im}X$.
Then $\dim_\F K=2$, $\dim_\F I=3$, and $K\subseteq I$ (see \cite[Chap.~2, \S~5]{Suprunenko2003}).
Since $S^3=(0)$, we have $SI\subseteq K$.
Therefore, in a basis of the space $\F^5$ whose first two vectors span $K$ and whose first three vectors span $I$, every matrix $X\in S$ has the block form
\[
    X=
    \begin{pmatrix}
        0&a(X)&c(X)\\
        0&0&d(X)\\
        0&0&0
    \end{pmatrix}
\]
with diagonal blocks of orders $2,1,2$.
The annihilator of $S$ is contained in the set of matrices of this form with $a=0$ and $d=0$.
By item~1 of Theorem~\ref{thm:kravchuk} its dimension equals $4$, so $\operatorname{Ann}S$ coincides with this set.
The commutativity condition for $X,Y\in S$ has the form $a(X)d(Y)=a(Y)d(X)$.
Since $S^2\ne(0)$, there exist $X_0,Y_0\in S$ for which the matrix $a(X_0)d(Y_0)=a(Y_0)d(X_0)$ is nonzero, and then $a(X_0)\ne0$ and $d(X_0)\ne0$.
For every $Y\in S$ the equality $a(X_0)d(Y)=a(Y)d(X_0)$ implies that $a(Y)=sa(X_0)$ and $d(Y)=sd(X_0)$ for some $s\in\F$.
Consequently, $S=\langle X_0\rangle_\F\oplus\operatorname{Ann}S$ and $\dim_\F S=5$.
By changing the bases of $K$ and of a complement to $I$ and subtracting an element of the annihilator, we reduce the matrix $X_0$ to the form $E_{1,3}+E_{3,4}$, that is, $S\sim\mathcal K$.

It remains to verify the properties of the representatives.
Direct multiplication gives $H_jH_k=g_{j,k}E_{1,5}$, $W_jW_k=g_{j,k}E_{1,5}$, as well as $T_1^2=E_{1,5}$, $T_1T_2=T_2T_1=E_{2,5}$, and $T_2^2=\kappa E_{1,5}+\delta E_{2,5}$.
Therefore, $\mathcal P$, $\mathcal H_G$, $\mathcal Q_{\kappa,\delta}$, and $\mathcal G_G$ are commutative subalgebras of $N_5(\F)$ of dimension $4$ and nilpotency index $3$.
For each of them the vectors $Xe_5$, where $X$ ranges over the four spanning matrices from \eqref{eq:n5_k_p}--\eqref{eq:n5_g}, together with the vector $e_5=Ee_5$ form a basis of $\F^5$.
Therefore, Lemma~\ref{lem:cyclic_vector} applies, by which these subalgebras are maximal and the first entries of their signatures equal $1$, and the third entries equal the dimensions of the annihilators by item~1 of Theorem~\ref{thm:kravchuk}.
For $\mathcal K$ a direct computation shows that $C_{M_5(\F)}(\mathcal K)=\F E\oplus\mathcal K$, which implies its maximality.
The signatures of the subalgebras in items~1, 2, and~5 differ from one another and from the signatures of the subalgebras in items~3 and~4.
Subalgebras in items~3 and~4 may have the same signature, but they are not conjugate because $\dim_\F\mathcal H_G^2=1$ and $\dim_\F\mathcal Q_{\kappa,\delta}^2=2$, and the dimension of the square is preserved under conjugation and under $\varphi$.
The conjugacy criteria follow from the isomorphism criteria established above, and for the images under $\varphi$ they are obtained by applying $\varphi$.
\end{proof}

\begin{remark}
\label{rem:n5_forms}
If $\operatorname{char}\F\ne2$, then the determinant defines a bijection $\mathfrak B_2(\F)\to\F^*/(\F^*)^2$, and the set $\mathfrak Q_2(\F)$ consists of the class of forms of rank $1$ and the classes of nondegenerate forms parametrized by the discriminant in $\F^*/(\F^*)^2$.
Let $\operatorname{char}\F=2$.
Then the forms $a\xi^2+b\xi\eta+c\eta^2$ with $b\ne0$ can be reduced to the form $\xi^2+\xi\eta+\epsilon\eta^2$, and their classes are parametrized by the elements $\epsilon$ of the quotient group $\F/\wp(\F)$, where $\wp(\F)=\{s^2+s\mid s\in\F\}$.
Forms $a\xi^2+c\eta^2$ belong to the same class if and only if the corresponding subspaces $a\F^2+c\F^2\subseteq\F$ over the field $\F^2=\{s^2\mid s\in\F\}$ differ by multiplication by an element of $\F^*$.
In addition, for $\operatorname{char}\F=2$ the set $\mathfrak B_2(\F)$ contains the class of the alternating form.
For $\F=\mathbb C$ we have $|\mathfrak B_2(\mathbb C)|=|\mathfrak B_3(\mathbb C)|=1$ and $|\mathfrak Q_2(\mathbb C)|=2$, and Theorem~\ref{thm:n5_classification} gives $1+2+2+4+1=10$ conjugacy classes, which agrees with the number of classes in \cite[Chap.~3, \S~2, Theorem~2]{Suprunenko2003}.
Over $\mathbb R$ the forms $\eta^2-\xi^2$ and $\eta^2+\xi^2$ are distinguished by isotropy, so $\mathcal Q_{1,0}$ and $\mathcal Q_{-1,0}$ are not conjugate.
After extending the field to $\mathbb C$, the substitution $\xi\mapsto\sqrt{-1}\,\xi$ takes one form to the other, and these algebras become conjugate.
\end{remark}

\begin{remark}
\label{rem:n5_comparison}
We compare Theorem~\ref{thm:n5_classification} with known results.
By a lemma of Laffey in \cite[\S~2]{Laffey1985}, for $n\leq13$ a local maximal commutative subalgebra $R\subseteq M_n(\F)$ with $R/\operatorname{rad}R\simeq\F$ and $(\operatorname{rad}R)^3=0$ has dimension at least $n$.
For $n=5$ this gives the lower bound $4$ for the dimension of the radical.
It is attained in items~2--5 of Theorem~\ref{thm:n5_classification}.
Over an algebraically closed field, Brown determined which of the local maximal commutative subalgebras of $M_5(\F)$ with radical of index $3$ admit the constructions $C_1$ and $C_2$ \cite[Theorem~4.5, items~\textup{(B), (E)}]{Brown1997}.
In the exceptional case~\textup{(II)} from \cite[Example~4.19\textup{(B)(iv)}]{Brown1997}, the two nilpotent generators in the basis $(e_1,e_4,e_2,e_5,e_3)$ have the form $T_1^{\mathsf T},T_2^{\mathsf T}$ from \eqref{eq:n5_q} with $\kappa=\delta=0$.
Consequently, the radical of the representative printed there is conjugate to $\varphi(\mathcal Q_{0,0})$, which has signature $(2,2,1)$.
The algebra $\mathcal Q_{0,0}$, which is isomorphic to it, has signature $(1,2,2)$ and forms a different conjugacy class.
In \cite[Example~2.7]{Song2004}, interchanging the basis vectors $e_1$ and $e_5$ takes the three nilpotent generators to the matrices $W_1,W_2,W_3$ from \eqref{eq:n5_g} with the identity matrix $G$.
\end{remark}

\end{document}